\documentclass[10pt, reqno]{amsart}
\usepackage{amsmath, amssymb, amsthm, enumerate, bbm, soul}
\usepackage[colorlinks, linkcolor=blue, citecolor=magenta, hypertexnames=false,backref]{hyperref} 
\usepackage[dvipsnames]{xcolor}

\usepackage{graphicx}
\usepackage{booktabs}
\usepackage[font=small]{caption} 
\usepackage[flushleft]{threeparttable}
\usepackage{mathtools, enumitem}
\usepackage{url}
\usepackage[T1,OT1]{fontenc}
\usepackage[subrefformat=parens]{subcaption}
\DeclareTextAccentDefault{\k}{T1} % for the Polish letter in Dabrowski

\def\spine{1.1in}
\usepackage[
heightrounded,
top=1in,
bottom=1.3in,
inner=\spine,
outer=\spine 
]{geometry} % 

\usepackage[final, expansion=true, protrusion=true, spacing=true, kerning=true]{microtype}
\microtypecontext{spacing= nonfrench}

\def\dim{\operatorname{dim}}

\def\R{\mathbb R}

\def\supp{\operatorname{supp}}
\def\theta{\vartheta}

\numberwithin{equation}{section}

\newtheorem{theorem}{Theorem}[section]
\newtheorem{lemma}[theorem]{Lemma}

\newtheorem{proposition}[theorem]{Proposition}
\newtheorem{corollary}[theorem]{Corollary}

\theoremstyle{definition}
\newtheorem{definition}[theorem]{Definition}
\newtheorem{example}[theorem]{Example}
\newtheorem{conjecture}[theorem]{Conjecture}

\title{Dimensionality of Equilibrium Measures for Riesz Energies}

\author[L. Kryvonos]{Liudmyla Kryvonos}
\address{Department of Mathematics and Statistics, University of North Florida, Jacksonville, FL 32224, USA}
\email{liudmyla.kryvonos@unf.edu}

\author[R. W. Matzke]{Ryan W. Matzke}
\address{Department of Mathematics, Applied Mathematics, and Statistics, Case Western Reserve University, Cleveland, OH 44106, USA}
\email{rwm106@case.edu}

\begin{document} 

\begin{abstract}
    In this paper, we investigate the Hausdorff dimension of the support of equilibrium measures for Riesz and other energies on compact polytopes. We show that if a kernel satisfies certain superharmonicity properties on hyperplanes of a given dimension, then mass concentrates on lower dimensional faces of polytopes. For Riesz kernels specifically, this implies that weaker repulsion results in lower-dimensional support on polytopes. This notably contrasts with the behavior on the ball, where there are no lower-dimensional faces for mass to concentrate. We also show that sufficiently strong local repulsion guarantees that equilibrium measures must have uncountable support. Finally, we consider the Reuleaux triangle, and find that its Riesz equilibrium measures behave unlike those of both the disc and the equilateral triangle with respect to when charge is guaranteed to concentrate on a finite number of points.
    %This paper is about dim-ensions for Riesz minimizers. Next paper will be about bright-ensions for Riesz minimizers.
\end{abstract}

\maketitle

\section{Introduction}
A fundamental question in potential theory is how a distribution of mutually repelling particles arranges itself when confined to a prescribed set. The answer depends not only on the strength and range of the interaction, but also on the geometry of the set on which the particles are allowed to lie. This behavior is familiar from electrostatics, where electric charge at equilibrium is distributed on the surface of a conductor.
Depending on the interaction kernel, the equilibrium measure for the corresponding energy may be absolutely continuous with respect to Lebesgue measure on the ambient Euclidean space, be concentrated on a lower-dimensional subset and hence singular with respect to it, or have both absolutely continuous and singular components.
Understanding where the minimizing mass is located, and how the dimension of its support changes with the interaction and geometry of the domain, is a very useful step towards determining exact minimizing distributions, which is generally a rather difficult problem.

\medskip
These questions arise in both discrete and continuous energy minimization. Throughout, let $A \subset \R^d$ be a nonempty compact set and let $K:A\times A\rightarrow(-\infty,\infty]$ be a symmetric, lower semicontinuous kernel, which naturally means it is bounded from below on $A \times A$.

\subsection*{Discrete energy} For an $N$-point configuration (multiset) $\omega_N=\{x_1,\ldots,x_N\}\subseteq A$, its \textit{discrete $K$-energy} is
\begin{equation}\label{eq:energy-discrete}
 E_K(\omega_N):=\sum_{\substack{1 \leq i,j \leq N\\ i \neq j}} K(x_i,x_j).
\end{equation}
We denote the minimum $K$-energy for an $N$-point configuration in $A$ by
\begin{equation}\label{eq:minimal discrete energy}
\mathcal{E}_K(A,N):=\min_{\omega_N \subseteq A} E_K(\omega_N).
\end{equation}
Any configuration attaining $\mathcal{E}_K(A,N)$ is called a \textit{$K$-energy minimizing $N$-point configuration on $A$} or an \textit{optimal configuration}. The compactness of $A$ and the lower semicontinuity of $K$ guarantee that such a configuration exists.

\medskip
\subsection*{Continuous energy} The continuous version of the problem is formulated in terms of the space $\mathcal{P}(A)$ of Borel probability measures supported on $A$. The \textit{potential} and \textit{energy} of $\mu \in \mathcal{P}(A)$ are, respectively,
\begin{equation}\label{eq:energy-continuous}
 U_K^{\mu}(x):=\int_{A} K(x,y) \, d\mu(y),
 \qquad
 I_K[\mu]:=\iint_{A \times A} K(x,y) \, d\mu(x) \, d\mu(y),
\end{equation}
with the minimal continuous energy given by the Wiener constant
\begin{equation}\label{eq:intro-robin}
 W_K(A):=\inf_{\mu \in \mathcal{P}(A)} I_K[\mu].
\end{equation}
A probability measure $\mu_{A,K}$ attaining this infimum is called an \textit{equilibrium measure}. As in the discrete case, such a measure exists by the compactness of $A$ and the lower semicontinuity of $K$ (see, e.g., \cite[Lemma 4.1.3]{BorHS19}). The connection between discrete and continuous minimizers becomes apparent as the number of points increases: for a broad class of kernels, the normalized counting measures of optimal $N$-point configurations weak$^*$ converge to the equilibrium measure as $N\rightarrow\infty$ (see, e.g., \cite[Theorem 4.2.2, Corollary 4.2.9]{BorHS19}).

\medskip
We denote by $\dim_H(E)$ the Hausdorff dimension of a set $E \subseteq \R^d$, that is,
\[
  \dim_H(E) := \inf\{t \geq 0 : \mathcal{H}_t(E) = 0\},
\]
where $\mathcal{H}_t$ is the $t$-dimensional Hausdorff measure. For a $k$-dimensional face of a polytope, or more generally a $k$-dimensional $C^1$ submanifold, this agrees with the usual dimension $k$. The main goal of this paper is to study the dimension of the support of the equilibrium measure $\mu_{A,K}$, that is, $\dim_H\big(\supp(\mu_{A,K})\big)$.

\subsection*{Riesz energies and main results} We consider the family of Riesz  kernels

\begin{equation}\label{eq:Riesz-kernel}
 K_s(x,y):=
 \begin{cases}
 \displaystyle \frac{1}{s}\,\|x-y\|^{-s},&s\neq0,\\[5pt]
 \displaystyle -\log\|x-y\|,&s=0,
 \end{cases}
\end{equation}
where $\| \cdot \|$ denotes the Euclidean norm. For brevity, we use the subscript $s$ instead of $K_s$ for our energy functionals and equilibrium measures, writing, for example, $\mathcal{E}_{s}$ instead of $\mathcal{E}_{K_s}$. Much of the literature on Riesz energies omits the factor $1/s$, considering energy maximization for the case $s < 0$. Our inclusion of this factor here allows us to use a single convention for all nonzero $s$, and only consider energy minimization. Unless otherwise noted, we restrict ourselves throughout to $s < \dim_H (A)$. For larger $s$, the Riesz kernels are generally not integrable, and the asymptotics of discrete energy minimizers in that range have been well studied for the sets we consider; see \cite[Chapters 8 and 9]{BorHS19}.

\medskip
Although Riesz kernels and energies have been studied for nearly a century, since their introduction by Marcel Riesz in \cite{Rie38}, little seems to be known about explicit equilibrium measures for the continuous energies. The introduction of \cite{DabO26} provides a thorough exposition of known results, and some explicit minimizers have recently been discovered for ellipsoids \cite{MorRST26} and compact homogeneous manifolds \cite{BelGHM26}.

\medskip
As the Riesz exponent $s$ decreases, the interaction becomes less singular at short distances, resulting in weaker repulsion between particles, and local interactions playing a less important role when minimizing the energy. Consequently, one should expect the distribution of an equilibrium measure, and even the dimension of its support, to change with $s$, and this phenomenon has appeared in various works.
%A classical example is the unit ball in $\R^d$. For $-2<s\le d-2$, its Riesz equilibrium measure is the normalized surface measure on $\S^{d-1}$. In contrast, for $d-2<s<d$, the equilibrium measure is supported on the entire ball and has density proportional to 
%$$
%(1-\lVert x\rVert^2)^{(s-d)/2},
%\qquad \lVert x\rVert<1,
%$$
%with respect to Lebesgue measure. This density is integrable but becomes singular near the boundary. These results go back to M. Riesz  \cite{Rie38}; see also \cite{Lan72,ChaSW22}. 
In \cite[Theorem 1]{Wal65}, Wallin proved that for any compact set $A\subset\R^d$ with nonempty interior and $d-2 < s < d$, $A^{\circ} \subset \supp(\mu_{A,s})$, meaning the support must be full dimensional.
%Moreover, the restriction of $\mu_{A,s}$ to $\textnormal {int} \:A$ is absolutely continuous with respect to Lebesgue measure, with a positive, real-analytic density. Under additional geometric regularity assumption on $A$, Wallin \cite[Theorem~4]{Wal65} also showed that the density has the same power-law behavior near the boundary as in the case of the ball, growing like $\textnormal{dist}(x,\partial A)^{(s-d)/2}$ along the inward normal. 
On the other hand, for $s \leq d-2 $, classical potential theory shows that an equilibrium measure is supported on the outer boundary of $A$ (see, e.g., \cite[Theorem 4.5.8]{BorHS19}). 
Thus, for many sets with nonempty interior, such as polytopes and some star bodies, the value $s = d-2$ marks a transition from full-dimensional to lower-dimensional support of the equilibrium measure. Such a drop in dimension need not occur for every set, however. For the Mandelbrot set $M \subset \mathbb{R}^{2}$, the support of the logarithmic equilibrium measure is all of $\partial M$ \cite[Proposition 3.3]{BakD11}, which has Hausdorff dimension $2$, as shown by Shishikura \cite[Theorem A]{Shi98}. Hence the support still has dimension $2$ at $s = d-2 = 0$, and no drop in dimension occurs. 

\medskip
In the case that $s = d-2$, $\supp(\mu_{A,s})$ should be ``most'' of the outer boundary of $A$, or exactly the outer boundary, meaning that we generally still have positive dimension for the support if $d \geq 2$ \cite[Theorem 4.5.12]{BorHS19}. However, for $s < -2$, it is known that an equilibrium measure must have finite support \cite[Theorem 12]{Bjo56}, meaning zero-dimensional support. A natural question is whether discrete (or finite) support is possible for any $s > -2$. No statement can be made for all compact sets, as for the ball $A = \overline{B(0,1)}$, it is known that for $-2 < s \leq d-2$, $\supp(\mu_{A,s}) = \partial B(0,1)$, while it follows from \cite[Theorem 9]{Bjo56} that for the cube $C = [0,1]^d$, $\supp(\mu_{C,s})$ must be a subset of the vertices of $C$ if $s < -1$. However, in these examples, we see an important geometric difference between the sets playing a role: the cube $C$ has lower dimensional faces for the charge to concentrate on as the repulsion weakens (much like how charge concentrates on the boundary as $s$ decreases from $d$ to $d-2$), while the ball $A$ does not.  

\medskip
The main result of this paper generalizes this phenomenon, showing that for polytopes, as $s$ decreases, charge concentrates on lower dimensional faces. By a \emph{polytope} $E \subset \R^d$ we mean a finite union of $d$-dimensional (compact) convex polytopes, as in \cite[Definition 1]{GraPSS18}. In particular, $E$ is compact and has nonempty interior, but is not necessarily convex. The boundary of each $k$-dimensional face of $E$, $1 \leq k \leq d$, is contained in the union of its faces of dimension $k-1$.

\begin{theorem}\label{thm:Support of minimizer for polytopes contained in skeletons}
Let $E \subset \mathbb{R}^d$ be a polytope and for  each $k \in \{0, 1, ..., d\}$, let $F_{k,1}, ..., F_{k,M_k}$ be the $k$-dimensional faces of $E$, and let $F_k = \cup_{j=1}^{M_k} F_{k,j}$. If $q \in \{1, ..., d\}$, $s \leq q-2$, and $\mu_{E,s}$ is an $s$-energy minimizing probability measure over $\mathcal{P}(E)$, then $\operatorname{supp}(\mu_{E,s}) \subseteq F_{q-1}$.
\end{theorem}
Thus, as $s$ decreases, the equilibrium measure is confined to faces of progressively lower dimension. In particular, since $F_{q-1}$ is a finite union of $(q-1)$-dimensional faces, Theorem \ref{thm:Support of minimizer for polytopes contained in skeletons} gives an upper bound on the dimension of the support of $\mu_{E,s}$: for $-2 < s \leq d-2$, choosing the smallest admissible value $q = \lceil s \rceil + 2$ yields
\begin{equation}\label{eq:upper bound on dimension of support}
  \dim_H\big(\supp(\mu_{E,s})\big) \leq \lceil s \rceil + 1.
\end{equation}
For $s \leq -1$, the dimension is determined immediately: taking $q = 1$, the support lies in the vertex set $F_0$, so it is a finite set and $\dim_H(\supp(\mu_{E,s})) = 0$. The logarithmic case $s = 0$ is another instance in which the dimension of the support is known exactly, as the following corollary shows.

\begin{corollary}\label{cor:log energy minimizer has 1 dimensional support}
Let $d \geq 2$, let $E \subset \R^d$ be a polytope, and let $\mu_{E,0}$ be the equilibrium measure for the logarithmic energy on $E$. Then
$\dim_H\big(\supp(\mu_{E,0})\big) = 1.
$
\end{corollary}

Outside the cases $s \leq -1$ and $s = 0$, the dimension of the support is not known. The only general lower bound we are aware of comes from the finiteness of the energy. For $s \geq 0$, a measure with finite $s$-energy cannot give positive mass to sets of dimension less than $s$, nor to countable sets. For $s > 0$, this result was first proved by Frostman \cite{Fro35} and can be found, for example, in \cite[Theorem 4.13]{Fal03} and \cite[Theorems 4.3.1 and 4.3.3]{BorHS19}, which, together with the discussion preceding Theorem 4.3.1, also covers the logarithmic case $s = 0$. We state it in the following form.

\begin{theorem} \label{thm:Trivial lower bound on dimension}
Suppose $A \subset \mathbb{R}^d$ is compact. Then
\begin{enumerate}
    \item If $0 \leq  s < d$, $\mu \in \mathcal{P}(A)$, and $I_s[\mu] < \infty$, then $\supp(\mu)$ is uncountable, $\dim_H(\supp(\mu)) \geq s$, and $\mathcal{H}_s(\supp(\mu)) = \infty$.
    \item If $\dim_H(A) > s$, then $W_s(A) < \infty$.
\end{enumerate}
\end{theorem}

\begin{figure}[h]
\begin{subfigure}[b]{.49\linewidth}
\centering
\includegraphics[width=.6\textwidth]{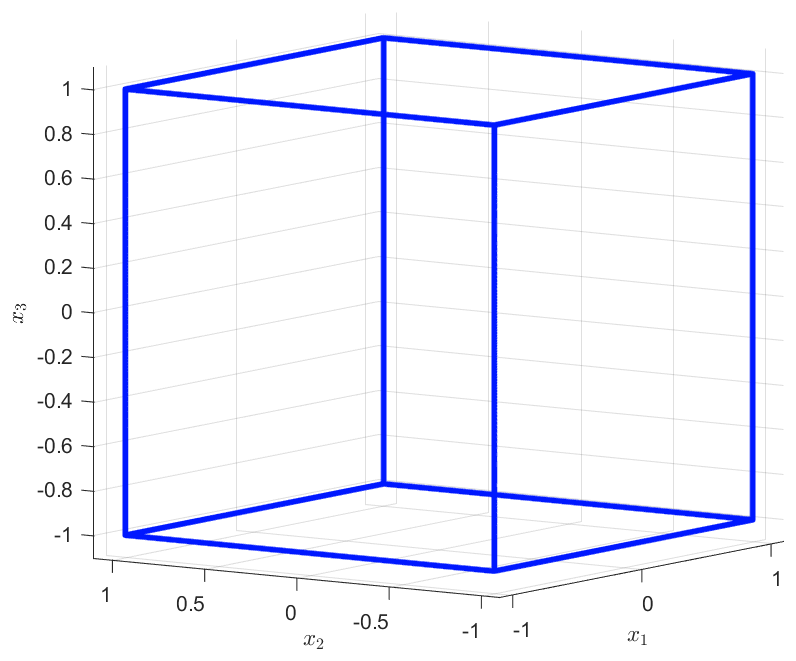}
\caption{$s=0$}
\end{subfigure}\hfill
\begin{subfigure}[b]{.49\linewidth}
\centering
\includegraphics[width=.6\textwidth]{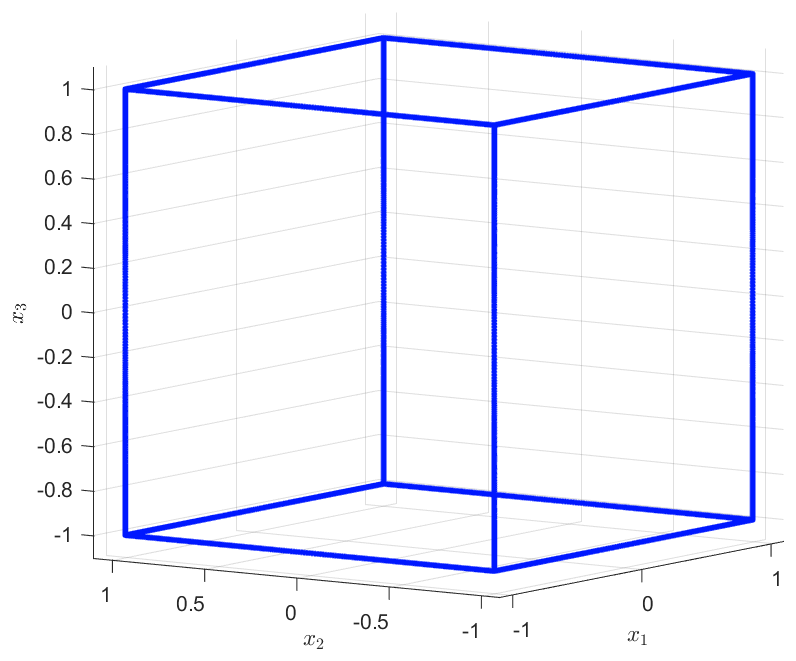}
\caption{$s= -0.4$}
\end{subfigure}
\begin{subfigure}[b]{.49\linewidth}
\centering
\includegraphics[width=.6\textwidth]{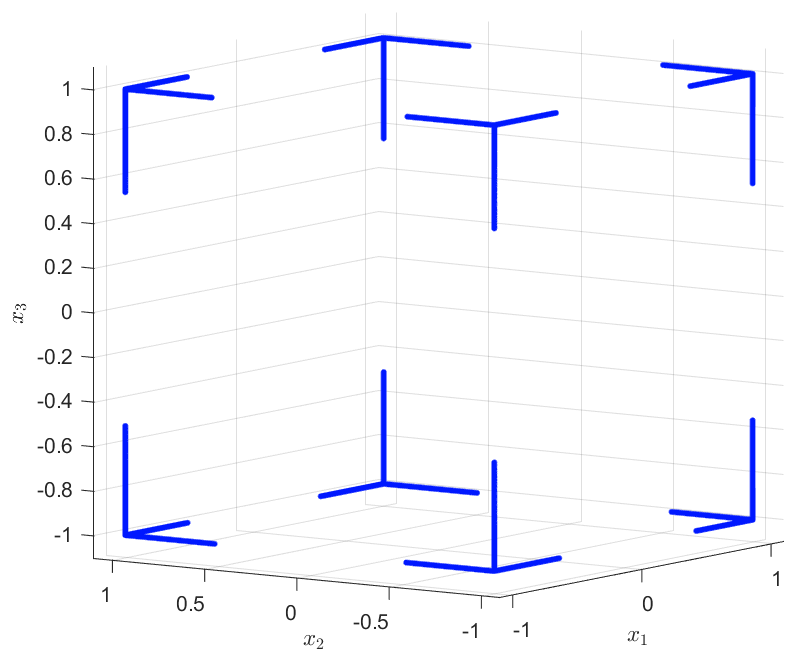}
\caption{$s=-0.5$}
\end{subfigure}
\begin{subfigure}[b]{.49\linewidth}
\centering
\includegraphics[width=.6\textwidth]{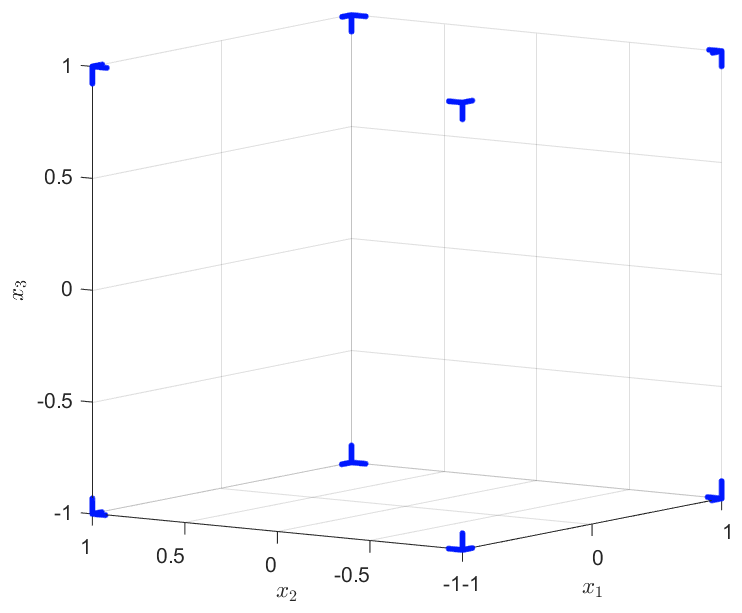}
\caption{$s = -0.7$}
\end{subfigure}
\caption{Results of numerical experiments performed by Robert Womersley for minimizing Riesz $s$-energy on the cube $[-1,1]^3$.  The experiments involved a gradient descent of $12000$ particles. The blue in each figure shows where particles concentrated. We can see that for $s=0$, which is the logarithmic energy, and the case $s= -0.4$, the mass spread throughout the edges of the cube, but then as the repulsion decreased, mass congregated towards the vertices without entirely concentrating at them.}
\label{fig:experiments on the cube}
\end{figure}

For a polytope $E$ and $0 \leq  s \leq d-2$, Theorem \ref{thm:Trivial lower bound on dimension} and \eqref{eq:upper bound on dimension of support} together give
\[
  s \leq \dim_H\big(\supp(\mu_{E,s})\big) \leq \lceil s \rceil + 1,
\]
so the two bounds differ by at least one. For general compact sets, one cannot expect an improvement of this lower bound, as for any small $\varepsilon > 0$ there is a compact set $A$ with dimension $s+\varepsilon$, for which $W_s(A)< \infty$ and $s \leq \dim_H(\supp(\mu_{A,s})) \leq \dim_H(A) = s+\varepsilon$. However, for polytopes, we expect that the lower bound can be improved, and moreover that the dimension is equal to the upper bound. Numerical experiments performed by Robert Womersley on the cube, some of which are shown in Figure \ref{fig:experiments on the cube}, suggest that the support fills the entire skeleton allowed by Theorem \ref{thm:Support of minimizer for polytopes contained in skeletons} when $s$ is an integer, and that mass then concentrates toward lower dimensional faces as $s$ decreases, possibly reducing the size of the support, with the support finally dropping dimension at the next integer. For convex polytopes, in the logarithmic case, the following conjecture would strengthen Corollary \ref{cor:log energy minimizer has 1 dimensional support} from a statement about dimension to the identity $\supp(\mu_{E,0}) = F_1$.

\begin{conjecture}
Let $E \subset \mathbb{R}^d$ be a polytope and for  each $k \in \{0, 1, ..., d\}$, let $F_{k,1}, ..., F_{k,M_k}$ be the $k$-dimensional faces of $E$, and let $F_k = \cup_{j=1}^{M_k} F_{k,j}$. If $q \in \{1, ..., d\}$ and $q-3 < s \leq  q-2$, then $\dim_H(\supp(\mu_{E,s})) = q-1$. In addition, if $s = q-2$ and $E$ is a convex polytope, then $\supp(\mu_{E,s}) = F_{q-1}$.
\end{conjecture}

In the range $-1 < s < 0$, the conjecture predicts that the support is one-dimensional. While we cannot prove this, we can show that the support does not collapse to a finite set before $s$ reaches $-1$. In fact, the following result holds for a much wider class of sets than polytopes, a more general collection of kernels than the Riesz kernels, and local minimizers instead of global minimizers. In this paper, local minimizers are understood with respect to the topology induced by the Wasserstein $\infty$-metric on the set of probability measures, which we define in Section \ref{subsec:Frostman}.

\begin{theorem}\label{thm:Minimizers have no isolated points, General}
Suppose $A \subset \mathbb{R}^d$ is compact and has no isolated points. Let $f:[0, \operatorname{diam}(A)^2] \rightarrow (- \infty, \infty)$ be continuous, and locally Lipschitz on $(0, \operatorname{diam}(A)^2]$, and let $q := f(0)$. Suppose that for some $R \in (0, \operatorname{diam}(A)^2]$, $f(r) < q$ for all $r \in (0, R)$, and that $\lim\limits_{r \rightarrow 0^+} \frac{\sqrt{r}}{f(r)-q} = 0$. Let $K_f(x,y) = f(\|x-y\|^2)$ for all $x,y \in A$. If $\nu \in \mathcal{P}(A)$ is a local minimizer of $ I_{K_f}$ under the Wasserstein $\infty$-metric on $\mathcal{P}(A)$, then $\supp(\nu)$ has no isolated points (i.e. it is a perfect set).
\end{theorem}

The natural corollary for Riesz kernels is the following result.

\begin{corollary}\label{thm:Minimizers have no isolated points}
Suppose $A \subset \mathbb{R}^d$ is compact and has no isolated points. If $-1 < s<0$ and $W_s(A) < \infty$, then $\supp(\mu_{A,s})$ has no isolated points (i.e. it is a perfect set).
\end{corollary}

From Theorem \ref{thm:Trivial lower bound on dimension}, we see that if we have a kernel with local behavior similar to an integrable singular Riesz kernel, $0 \leq s < \dim_H(A)$, then the support of an equilibrium measure also cannot have isolated points. The fact that sufficiently strong local repulsion guarantees that mass cannot concentrate on a countable set when minimizing energy was known; however, Theorem \ref{thm:Minimizers have no isolated points, General} now shows that the strength of repulsion required for this need not be singular. It acts as a complement to the results of Bj\"{o}rck \cite[Theorem 12]{Bjo56} and Carrillo, Figalli, and Patacchini \cite[Theorem 1.1]{CarFP17}, whose results show that for sufficiently weak repulsion ($s < -2$), finite support for (locally) minimizing measures is guaranteed. We note that the latter paper's results were for kernels on $\mathbb{R}^d$, but the proof works if one restricts to a compact set as well. These results cannot be improved,  since for $s \in [-2, -1]$, $I_s$ can have both finite and perfect sets as the support for equilibrium measures, as in the cases of the cube and ball, respectively. For the result on the ball with $s = -2$, see \cite[Theorem 5]{Bjo56}.

Finally, we note that the methods and results throughout this paper allow us to better understand the support of equilibrium measures for Riesz and other energies on sets other than polytopes, as we show in Example \ref{ex:Cylinder}.

\subsection*{Comparison to the noncompact setting}

The results above rely in an essential way on the compactness of $A$, and the situation changes considerably without it. For noncompact $A$, there is no longer a geometric constraint that guarantees the existence of a minimizer, so one must introduce another form of confinement. This can be done, for instance, by adding an attractive external field, or by modifying the kernel so that particles repel each other at short range but attract each other at larger distances. Both situations are the subject of past and ongoing research (see, e.g., \cite{Bil18, BraDS14, ChaSW23, DraOSW23, Zor23} for Riesz energy with an external field and \cite{BalCLR13b, BalCY14, BurCH20, CanCP15, DavLM22, DavLM23, Fra22, GutCO22, KanKLS21} for repulsive--attractive kernels). 

\medskip
When the confinement of the charge comes from an attractive external field, we can see from \cite[Proposition 2.13]{Lop10}, \cite[Theorem 3.2 and Example 3.2]{MhaS92}, and \cite[beginning of page 4]{AgaDKKMMS19} that if the local repulsion is of strength $\frac{1}{(d-2) \|x-y\|^{d-2}}$, one should instead expect full dimensional support of an equilibrium measure, and expect a drop in dimension for the support of minimizers for weaker repulsion and a sufficiently strong external field \cite{ChaSW22, ChaMSVW25}.

\medskip
A similar picture holds when the kernel is modified to be repulsive--attractive. From \cite[Theorem 3.4]{CarDM16} and \cite[Theorem 2]{Fra22}, we can see that when the local repulsion is of strength $\frac{1}{(d-2) \|x-y\|^{d-2}}$, one should again expect full dimensional support of an equilibrium measure, and expect a drop in dimension for weaker repulsion and sufficiently strong attraction \cite{CarS23, FraM25}.  However, this drop is not as big as for polytopes. Balagu\'e, Carrillo, Laurent, and Raoul \cite[Theorem 1]{BalCLR13a} showed that for a general class of repulsive--attractive kernels on $\mathbb{R}^d$, if the local repulsion is of strength $\frac{1}{s\|x-y\|^s}$ for $s \in (-2,d-2)$, then the support of an equilibrium measure is of dimension at least $s+2$. In our setting, with the same local repulsion, Theorem \ref{thm:Support of minimizer for polytopes contained in skeletons} shows instead that the support of our equilibrium measures is of dimension at most $\lceil s \rceil +1$.

\subsection*{Organization of the paper}
Section \ref{sec:Background} collects necessary background on energy optimization and superharmonic functions. Section \ref{sec:General kernels} treats general superharmonic kernels on polytopes, proving a generalization of Theorem \ref{thm:Support of minimizer for polytopes contained in skeletons}, and Section \ref{sec:Riesz} applies these results to the Riesz kernels and proves our main results. Section \ref{sec:Reuleaux} is devoted to the Reuleaux triangle, showing that, unlike with the equilateral triangle, mass does not concentrate at the vertices for the Riesz energy with $s=-1$, but does for a lower value of $s$.

\section{Background}\label{sec:Background}

In this section we collect the necessary background for this paper.

\subsection{Energy Theoretic Background}\label{subsec:Frostman}

Throughout this subsection, $A \subset \R^d$ is a compact set and $K : A \times A \rightarrow (-\infty, \infty]$ is a symmetric, lower semicontinuous kernel. An important property for connecting minimizers of the discrete and continuous energies, and determining the equilibrium measure, is a special kind of positive definiteness.

\begin{definition}[{\cite[Definition 4.2.5]{BorHS19}}]\label{def:CSPD}
The kernel $K$ is \emph{conditionally strictly positive definite} on $A$ if, for every finite signed Borel measure $\nu$ supported on $A$ such that $\nu(A) = 0$ and the energy $I_K[\nu]$ in \eqref{eq:energy-continuous} is well-defined, we have $I_K[\nu] \geq 0$, with equality only if $\nu \equiv 0$.
\end{definition}

Since $A$ is compact and $K$ is lower semicontinuous, a $K$-equilibrium measure on $A$, that is, a minimizer in \eqref{eq:intro-robin}, exists \cite[Lemma 4.1.3]{BorHS19}. As the following proposition shows, conditional strict positive definiteness makes it unique.

\begin{proposition}[{\cite[Theorem 4.2.7]{BorHS19}}]\label{prop:uniqueness}
If $K$ is conditionally strictly positive definite on $A$ and $W_K(A) < \infty$, then the $K$-equilibrium measure on $A$ is unique.
\end{proposition}

Uniqueness also implies that, as the number of points grows, optimal configurations are distributed according to the equilibrium measure.

\begin{proposition}[{\cite[Corollary 4.2.9]{BorHS19}}]\label{prop:convergence of minimizer}
Suppose that $K$ is conditionally strictly positive definite on $A$ and $W_K(A) < \infty$. For each $N \geq 2$, let $\omega_N^*$ be an optimal $N$-point configuration on $A$. Then
$$ \lim\limits_{N \rightarrow \infty} \frac{1}{N} \sum_{x \in \omega_N^*} \delta_x = \mu_{A,K}$$
in the weak$^*$ sense.
\end{proposition}

Note that the assumption $W_K(A) < \infty$ cannot be dropped: if $W_K(A) = \infty$, then every $\mu \in \mathcal{P}(A)$ has infinite energy and is therefore an equilibrium measure. Sets on which every probability measure has infinite energy are exactly the sets of capacity zero, which we now define. 

\begin{definition}\label{def:capacity}
Let $B \subseteq A$ be compact. If $K$ is positive, the \emph{$K$-capacity} of $B$ is $\operatorname{cap}_K(B) := 1/W_K(B)$, so that $\operatorname{cap}_K(B) = 0$ if and only if $W_K(B) = \infty$. For the logarithmic kernel $K_0$, the \emph{logarithmic capacity} of $B$ is $\operatorname{cap}_{\log}(B) := e^{-W_0(B)}$. For a general kernel $K$, which may take negative values, we only say that $B$ has \emph{$K$-capacity zero} if $W_K(B) = \infty$, and \emph{positive $K$-capacity} if $W_K(B) < \infty$.
\end{definition}

In every case, $B$ has capacity zero if and only if $W_K(B) = \infty$, that is, if and only if $I_K[\nu] = \infty$ for every $\nu \in \mathcal{P}(B)$. We say that a property holds \emph{quasi-everywhere} (q.e.) on $A$ if it holds outside a countable union of compact sets of $K$-capacity zero. These sets are negligible for measures of finite energy: if $\mu$ is a finite positive Borel measure on $A$ with $I_K[\mu] < \infty$, then $\mu(B) = 0$ for every compact set $B \subseteq A$ of $K$-capacity zero \cite[Lemma 4.2.13]{BorHS19}.

\medskip

The following conditions, first discovered by Frostman \cite{Fro35}, describe equilibrium measures in terms of their potentials.

\begin{theorem}[{\cite[Theorems 4.2.14--4.2.16]{BorHS19}}]\label{thm:Frostman}
Suppose that $A$ has positive $K$-capacity. Then $\mu \in \mathcal{P}(A)$ is an equilibrium measure $\mu_{A,K}$ only if it satisfies the \emph{Frostman conditions}: for some finite constant $C$,
\begin{equation}\label{eq:Frostman}
\begin{aligned}
  U_K^{\mu} &\geq C \quad \text{q.e.\ on } A,\\
  U_K^{\mu} &\leq C \quad \text{on } \supp(\mu).
\end{aligned}
\end{equation}
In this case $C = W_K(A)$. If, in addition, $K$ is conditionally strictly positive definite on $A$, then $\mu$ is the equilibrium measure if and only if it satisfies the Frostman conditions.
\end{theorem}

\medskip
Our paper focuses on Riesz energies for $-2 < s < d$.  For these $s$, the kernel $K_s$ is conditionally strictly positive definite on every compact set $A \subset \R^d$ of positive $s$-capacity \cite[Theorems 4.4.5 and 4.4.8]{BorHS19}. Moreover, for $s < 0$ the kernel $K_s$ is continuous and hence bounded on $A \times A$, so every nonempty compact subset of $A$ has positive $s$-capacity. Thus, for $-2 < s < 0$, the first condition in \eqref{eq:Frostman} holds at every point of $A$.

An analogue of the Frostman conditions was proven for local minimizers, under the Wasserstein $\infty$-metric, of certain energies on $\mathbb{R}^d$ in \cite[Propositions 1 \& 2]{BalCLR13a}. We will include the proof of the less general result we need for our setting for completeness.

Recall that the set of \textit{couplings} of $\mu, \nu \in  \mathcal{P}(A)$ is
\begin{equation}
    \Pi (\mu, \nu) := \{ \pi \in \mathcal{P}(A \times A): \text{ for all } B \in \mathcal{B}(A),  \;  \pi(B \times A) = \mu(B) \text{ and } \pi(A \times B) = \nu(B) \},
\end{equation}
where $\mathcal{B}(A)$ is the family of Borel subsets of $A$. These are also known as \textit{transference plans} between $\mu$ and $\nu$. The Wasserstein $\infty$-distance between two probability measures is defined by
\begin{equation}
    d_{\infty}(\mu, \nu) = \inf_{\pi \in \Pi(\mu, \nu)} \sup_{(x,y) \in \supp(\pi)} \|x-y\|,
\end{equation}
and this distance induces a complete metric structure on $\mathcal{P}(A)$ \cite{GivS84}, allowing us to consider local minimizers of energies, in which case, we have a local version of the Frostman conditions. Here and throughout, $B(x,r)$ denotes the open ball in $\mathbb{R}^d$ centered at $x$ of radius $r$.

\begin{proposition}\label{prop:Frostman for Wasserstein local minimizers}
    Let $A \subset \mathbb{R}^d$ be nonempty and compact, and $K:A \times A \rightarrow (- \infty, \infty)$ be continuous. Let $\mu \in \mathcal{P}(A)$ be a local minimizer of $I_K$ with respect to $d_{\infty}$. If $z \in \supp(\mu)$, then there is some $\varepsilon > 0$ such that $U_K^{\mu}(y) \geq U_K^{\mu}(z)$ for all $y \in A \cap B(z, \varepsilon)$.
\end{proposition}

\begin{proof}
Suppose, indirectly, that there is some $z \in \supp(\mu)$ which is not a local minimizer of $U_K^{\mu}$. Since $A$ is compact and $K$ is continuous, we know that for any $\nu \in \mathcal{P}(A)$, $U_K^{\nu}$ is continuous and therefore bounded. Let $\varepsilon >0$. There is some $y \in A \cap B(z, \varepsilon)$ such that $U_K^{\mu}(y) < U_K^{\mu}(z)$. Since $U_K^{\mu}$ is continuous, there exists some $q \in \big(0, U_K^{\mu}(z) - U_K^{\mu}(y) \big) $ and $\delta \in (0, \varepsilon)$ such that for all $x \in A \cap B(z, \delta)$,
    \begin{equation}\label{eq:Wasserstein Frostman potential inequalities}
        U_K^{\mu}(y) < U_K^{\mu}(z) - q \leq U_K^{\mu}(x). 
    \end{equation}
Let $\lambda \in \mathcal{P}(A)$ be defined by 
\begin{equation}
    \lambda(B) := \frac{\mu( B \cap B(z, \delta) )}{\mu(B(z, \delta))}  
\end{equation}
for all $B \in \mathcal{B}(A)$. Note that since $z \in \supp(\mu)$, we have $\mu(B(z, \delta)) > 0$. Setting $\mu_t :=\mu - t \lambda + t \delta_y$, we see that for $t \in [0,1]$,
\begin{equation}
    I_K[\mu_t] = I_K[\mu] + 2t \Big( U_K^{\mu}(y) - \int_{A} U_K^{\mu} (x) d \lambda(x) \Big) + t^2 \Big(  K(y,y) + I_K[\lambda] - 2 U_K^{\lambda}(y) \Big).
\end{equation}
From \eqref{eq:Wasserstein Frostman potential inequalities}, we see that $I_K[\mu_t] < I_K[\mu]$ for all sufficiently small $t > 0$. Moreover, $\mu_t$ is obtained from $\mu$ by moving mass only from $B(z, \delta)$ to $y$, so $d_{\infty}(\mu, \mu_t) \leq \delta + \varepsilon < 2 \varepsilon$. Since $\varepsilon > 0$ was arbitrary, $\mu$ is not a local minimizer of $I_K$ with respect to $d_{\infty}$, a contradiction.
\end{proof}

An interested reader can find more details about Wasserstein metrics and optimal transport in general in \cite{Vil03}.

\subsection{Subharmonic and Superharmonic Kernels}

We collect some definitions and results pertaining to subharmonic, superharmonic, and harmonic functions, described on hyperplanes in $\mathbb{R}^d$.

Let $P$ be a $q$-dimensional hyperplane in $\mathbb{R}^d$ passing through the origin, and $\Delta_P$ be the Laplace-Beltrami operator on $P$. Without loss of generality, we can assume that $P =\{ x = (x_1, ..., x_d) \in \mathbb{R}^d: x_1, ..., x_q \in \mathbb{R}, \; x_{q+1} = ... = x_d = 0 \}$, in which case $\Delta_P = \sum_{j=1}^{q} \frac{\partial^2}{\partial x_j^2}$.

Let $S_P(x,r)$ and $B_P(x,r)$ be the sphere and open ball in $P$ centered at $x$ and with radius $r$, respectively, and let $\mathbb{S}^{q-1} \subset \mathbb{R}^q$ denote the unit sphere centered at the origin. Let $G \subseteq P$. A function $f:G \rightarrow \mathbb{R}\cup\{\infty\}$ is \textit{superharmonic} (on $G$) if $f$ is lower semicontinuous, not identically $\infty$, and for all $x \in G$ and $r$ sufficiently small,
\begin{equation}\label{eq:Superharmonic Def}
f(x) \geq \frac{1}{\mathcal{H}_{q-1}(\mathbb{S}^{q-1}) r^{q-1}} \int_{S_P(x,r)} f(y) d \mathcal{H}_{q-1}(y).
\end{equation}
We call a function $f$ \textit{subharmonic} (on $G$) if $-f$ is superharmonic. We call $f$ \textit{harmonic} (on $G$) if it is both subharmonic and superharmonic. We call $f$ strictly superharmonic (subharmonic) if the inequality is strict.

As an immediate consequence of the definition, we have the following lemma.

\begin{lemma}\label{lem:strict subharmonicity means not a constant}
Let $G \subseteq P$ be open in $P$. If $f$ is strictly subharmonic on $G$, then $f$ is not constant on any relatively open subset of $G$.
\end{lemma}

In addition, we have the following results:

\begin{theorem}[{\cite[Theorem 4.5.2]{BorHS19}}]\label{thm:Superharmonic and Minimum means constant}
Let $G \subseteq P$ be connected and open in $P$. If $f$ is superharmonic on $G$ and attains a minimum at some point in $G$, then $f$ is constant on $G$.
\end{theorem}

\begin{theorem}[{\cite[Theorem 4.5.3]{BorHS19}}]\label{thm:Laplace Sign Super Sub Harmonic Equivalence}
Let $f$ be a function twice continuously differentiable in a set $G \subseteq P$, open in $P$. Then $\Delta_P f(x) \leq 0$ in $G$ if and only if $f$ is superharmonic in $G$, and $\Delta_P f(x) \geq 0$ in $G$ if and only if $f$ is subharmonic in $G$.
\end{theorem}

The proof in \cite{BorHS19} also shows that if $\Delta_P f(x) < 0$ in $G$, then $f$ is strictly superharmonic in $G$, and if $\Delta_P f(x) > 0$ in $G$, then $f$ is strictly subharmonic in $G$. The converse implications do not hold in general, as the function $f(x) = -\|x\|^4$ shows at the origin.

%\RM{(Something neat I learned: A function is strictly superharmonic on $G$ if and only if $ \Delta f \leq 0$ everywhere in $G$, and $\{x \in G: \Delta f(x) < 0\} $ is dense. I can't find a reference for it, but if you follow the argument in \cite[Theorem 4.5.3]{BorHS19}, for the last integral in equation (4.5.4), density of this set and the continuity of the second derivative tells you that $\Delta f < 0$ on some open ball, i.e. a set of positive measure, meaning that the integral is going to be negative. I don't think we need to include that fact)}

\begin{theorem}[{\cite[Theorem 4.5.5]{BorHS19}}]\label{thm:Harmonic and constant on a subset}
If $G \subseteq P$ is connected and open in $P$, $f$ is harmonic in $G$ and $f(x) = c$ on a nonempty relatively open subset of $G$, then $f(x) = c$ for all $x \in G$. 
\end{theorem}
%\RM{(Note: In Euclidean space locally integrable functions satisfying the mean value property are analytic and have laplacian zero, so we do not need to assume differentiability)}

\section{Energy of Superharmonic Kernels on Hyperplanes}\label{sec:General kernels}

We first discuss results for general kernels of the form $K_{f}(x,y):= f(\|x-y\|^2)$, for some lower semicontinuous function $f:[0,\infty) \rightarrow (-\infty, \infty]$.  For brevity, we use the subscript $f$ instead of $K_f$ for our energy functionals and equilibrium measures, writing, for example, $\mu_{A,f}$ instead of $\mu_{A, K_f}$.

\begin{proposition}\label{prop:Isometries preserve superharmonicity}
Let $f:[0, \infty) \rightarrow (- \infty, \infty]$ be lower semicontinuous, twice continuously differentiable on $(0, \infty)$, and decreasing on $[0,\infty)$. Let $P$ and $P'$ be $q$-dimensional hyperplanes of $\mathbb{R}^d$. Then
\begin{itemize}
    \item\label{item:Isometries preserve superharmonicity 1} If for all $y \in P$, $h_{f,y}(x) :=f(\|x-y\|^2)$ is (strictly) superharmonic on $P$, then for all $z \in P'$, $h_{f,z}(x)$ is (strictly) superharmonic on $P'$.
    \item\label{item:Isometries preserve superharmonicity 2} If for all $y \in \mathbb{R}^d \setminus P$, $h_{f,y}(x)$ is (strictly) superharmonic on $P$, then for all $z \in \mathbb{R}^d \setminus P'$, $h_{f,z}(x)$ is (strictly) superharmonic on $P'$.
\end{itemize}
These statements also hold if we replace (strictly) superharmonic with (strictly) subharmonic or harmonic. The first statement also holds with $P \setminus \{y\}$ and $P' \setminus \{z\}$ in place of $P$ and $P'$.
\end{proposition}

\begin{proof}
We know that there is an isometry $g$ of $\mathbb{R}^d$ such that $g(P') = P$. Since $g$ preserves distances, for all $x, z \in \mathbb{R}^d$,
\begin{equation*}
h_{f,z}(x) = f(\|x-z\|^2) = f(\|g(x)-g(z)\|^2) = h_{f,g(z)}(g(x)).
\end{equation*}
Let $z \in \mathbb{R}^d$ and assume $h_{f, g(z)}$ is superharmonic on $P$. Then for $x \in P'$ and all sufficiently small $r > 0$,
\begin{align*}
h_{f,z}(x) & = h_{f, g(z)}( g(x))\\
& \geq \frac{1}{\mathcal{H}_{q-1}(\mathbb{S}^{q-1}) r^{q-1}} \int_{S_P(g(x),r)} h_{f, g(z)}( w) \, d \mathcal{H}_{q-1}(w)\\
& = \frac{1}{\mathcal{H}_{q-1}(\mathbb{S}^{q-1}) r^{q-1}} \int_{S_{P'}(x,r)} h_{f, z}( u) \, d\mathcal{H}_{q-1}(u),
\end{align*}
so $h_{f,z}$ is superharmonic on $P'$. The proofs for subharmonicity, strict super- or subharmonicity, and harmonicity are similar.

\end{proof}

\begin{proposition}\label{prop:Superharmonicity carries up in dimension}
Let $f:[0, \infty) \rightarrow (- \infty, \infty]$ be lower semicontinuous, twice continuously differentiable on $(0, \infty)$, and decreasing on $[0,\infty)$. Suppose that for all $y \in \mathbb{R}^d$, $h_{f,y}(x) :=f(\|x-y\|^2)$ is (strictly) superharmonic on a $q$-dimensional hyperplane $P$. Then for all $y \in \mathbb{R}^d$, $h_{f,y}$ is (strictly) superharmonic on all hyperplanes of dimension $q$ or greater.
\end{proposition}

\begin{proof}

For $q$-dimensional hyperplanes, the claim follows from Proposition \ref{prop:Isometries preserve superharmonicity}.

Let $H$ be an $n$-dimensional hyperplane for some $n \in \{ q+1, ..., d\}$. Following the proof of Proposition \ref{prop:Isometries preserve superharmonicity}, we can assume without loss of generality that $P =\{ x  \in \mathbb{R}^d: x_1, ..., x_q \in \mathbb{R}, \; x_{q+1} = ... = x_d = 0 \}$ and  $H =\{ x  \in \mathbb{R}^d: x_1, ..., x_n \in \mathbb{R}, \; x_{n+1} = ... = x_d = 0 \}$. Fix $y \in \mathbb{R}^d$. If $y \in H$, then $h_{f,y}$ achieves its maximum on $H$ at $y$, so $h_{f,y}$ satisfies \eqref{eq:Superharmonic Def} at $y$. Now assume that $x \in H$ and $x \neq y$. Then
\begin{align*}
\Delta_H h_{f,y}(x)& = \sum_{j=1}^{n} \frac{\partial^2}{\partial x_j^2} f( \|x-y\|^2)\\
& = \sum_{j=1}^{n} \frac{\partial}{\partial x_j} f'(\|x-y\|^2) 2 (x_j-y_j) \\
& =  \sum_{j=1}^{n} \Big( f''(\|x-y\|^2) 4 (x_j-y_j)^2 + 2 f'(\|x-y\|^2) \Big)\\
& = 4 f''(\|x-y\|^2) \Big(  \sum_{j=1}^{n} (x_j-y_j)^2 \Big) + 2 n f'(\|x-y\|^2).
\end{align*}
Let $g$ be an isometry on $\mathbb{R}^d$ that maps $x$ to $0$ and maps $y$ to $w_{x,y} \in \mathbb{R}^d$, with coordinates
\begin{equation*}
w_{x,y,i} = \begin{cases}
\Big( \frac{1}{q}\sum_{j=1}^{n} (x_j- y_j)^2  \Big)^{1/2} & i \in \{1, ...,q\}\\
0 &  i \in \{q+1, ..., n\}\\
y_i & i \in \{ n+1, ..., d\}
\end{cases}.
\end{equation*}
Since $\mathbb{R}^d$ is a two-point homogeneous space, and $\|w_{x,y}\| = \|x-y\| \neq 0$, such an isometry exists. We then have that
\begin{equation}\label{eq:Lower dimension laplacian for higher dimension laplacian}
    \begin{split}
    \Delta_H h_{f,y}(x)& = 4 f''(\|x-y\|^2) \Big(  \sum_{j=1}^{n} (x_j-y_j)^2 \Big) + 2 n f'(\|x-y\|^2)\\
& = 4 f''(\|w_{x,y}\|^2) \Big(  \sum_{j=1}^{n} (w_{x,y,j})^2 \Big) + 2 n f'(\|w_{x,y}\|^2)\\
& = \Delta_P h_{f,w_{x,y}}(0) + 2 (n-q) f'(\|w_{x,y}\|^2).    
    \end{split}
\end{equation}

Since $f$ is decreasing and differentiable on $(0, \infty)$ and $h_{f,w_{x,y}}$ is superharmonic on $P$, we therefore have, due to Theorem \ref{thm:Laplace Sign Super Sub Harmonic Equivalence}, that
\begin{equation*}
\Delta_H h_{f,y}(x) \leq 0.
\end{equation*}
Theorem \ref{thm:Laplace Sign Super Sub Harmonic Equivalence} then tells us that $h_{f,y}$ is superharmonic on $H$.

Suppose that $h_{f,y}$ is strictly superharmonic on $P$ for all $y \in \mathbb{R}^d$. Let $z \in P$. Then \eqref{eq:Superharmonic Def} implies that for all sufficiently small $r > 0$,
\begin{equation*}
f(0) = h_{f,z}(z) > \frac{1}{\mathcal{H}_{q-1}(\mathbb{S}^{q-1}) r^{q-1}} \int_{S_P(z,r)} h_{f,z}(u) d\mathcal{H}_{q-1}(u) = f(r^2),
\end{equation*}
since $\|u-z\| = r$ on $S_P(z,r)$. The function $f$ is decreasing, therefore $f(0) > f(r^2)$ for all $r > 0$. Now let $y \in H$. Since $\|u-y\| = r$ for all $u \in S_H(y,r)$, the average of $h_{f,y}$ over $S_H(y,r)$ is also $f(r^2)$, which is strictly less than $f(0) = h_{f,y}(y)$. Hence $h_{f,y}$ satisfies \eqref{eq:Superharmonic Def} on $H$ with a strict inequality at $x = y$.

Next, let $y \in \mathbb{R}^d$ and $x \in H$ with $x \neq y$, and suppose, indirectly, that equality holds in \eqref{eq:Superharmonic Def} on $H$ at $x$ for some $r$ with $r < \|x-y\|$. For $\rho \in (0, r]$, let
\begin{equation*}
\psi(\rho) := \frac{1}{\mathcal{H}_{n-1} (\mathbb{S}^{n-1}) \rho^{n-1}} \int_{S_H(x, \rho)} h_{f,y} (u) d\mathcal{H}_{n-1}(u),
\end{equation*}
so that $\psi(\rho) \rightarrow h_{f,y}(x)$ as $\rho \rightarrow 0^+$. By \cite[Equation (4.5.4)]{BorHS19}, $\psi'( \rho)$ is a positive multiple of the integral $\int_{B_H( x, \rho)} \Delta_H h_{f,y} \, d\mathcal{H}_n$. As shown above, $\Delta_H h_{f,y} \leq 0$ on $H \setminus \{y\}$, so $\psi'(\rho) \leq 0$ and $\psi$ is decreasing. Since $\psi(r) = h_{f,y}(x)$, $\psi$ is constant on $(0,r]$, and so $\Delta_H h_{f,y} = 0$ on $B_H(x,r)$. By \eqref{eq:Lower dimension laplacian for higher dimension laplacian}, for every $t \in B_H(x,r)$,
\begin{equation*}
0 = \Delta_H h_{f,y}(t) = \Delta_P h_{f,w_{t,y}}(0) +  2(n-q) f'(\|t-y\|^2).
\end{equation*}
Using Theorem \ref{thm:Laplace Sign Super Sub Harmonic Equivalence}, we see that both terms on the right are nonpositive, since $f$ is decreasing and $h_{f,w_{t,y}}$ is superharmonic on $P$. As $n > q$, this gives $f'(\|t-y\|^2) = 0$ for all $t \in B_H(x,r)$. The values $\|t-y\|^2$ fill some open interval $(a,b)$, so $f$ is constant on $(a,b)$. But then, for $z \in P$, $h_{f,z}$ is constant on the nonempty open set $\{u \in P : a < \|u-z\|^2 < b\}$, which contradicts strict superharmonicity of $h_{f,z}$ on $P$, due to Lemma \ref{lem:strict subharmonicity means not a constant}. Hence $h_{f,y}$ is strictly superharmonic on $H$.

\end{proof}

\begin{corollary}\label{cor:Superharmonicity carries up in dimension}
Let $f:[0, \infty) \rightarrow (- \infty, \infty]$ be lower semicontinuous, twice continuously differentiable on $(0, \infty)$, and strictly decreasing on $[0,\infty)$. Suppose that for all $y \in \mathbb{R}^d$, $h_{f,y}(x) :=f(\|x-y\|^2)$ is superharmonic on a $q$-dimensional hyperplane $P$. Then for all $y \in \mathbb{R}^d$, $h_{f,y}$ is strictly superharmonic on all hyperplanes of dimension $q+1$ or greater.
\end{corollary}
The proof is identical to that of Proposition \ref{prop:Superharmonicity carries up in dimension}, except using the fact that there is a strict maximum of $h_{f,y}$ at $y$, and that $f'$ cannot be identically zero on any interval.

\medskip
Given $B \subseteq P$, we will denote the boundary of $B$ relative to $P$ as $\partial_P B$. Given a nonempty compact set $A \subset P$, let $D$ be the union of the unbounded connected components of $P \setminus A$. Then $D$ is open in $P$. We call the boundary $\partial_P D$ of $D$ the \textit{outer boundary of $A$ in $P$} and denote it by $\partial_{\infty,P} A$. The following theorem shows that, under suitable superharmonicity conditions on the kernel $K_f$, the points of an optimal configuration on $A$ that lie on a hyperplane $P$ must lie on the outer boundary of $A \cap P$ in $P$.

\begin{theorem}\label{thm:General Discrete energy, minimum is on lower dim boundary}
Let $P$ be a $q$-dimensional hyperplane in $\mathbb{R}^d$, with $1 \leq q \leq d$, and $A \subset \mathbb{R}^d$ be compact. Let $A_P := A \cap P$. Let $f:[0, \infty) \rightarrow (- \infty, \infty]$ be lower semicontinuous and twice continuously differentiable on $(0, \infty)$. Suppose that $\omega_N$ is an $f$-energy minimizing $N$-point configuration for $A$. Then $\omega_{N,P} := \omega_N \cap P \subseteq \partial_{\infty, P} A_P$ if one of the following conditions holds:
\begin{enumerate}
\item\label{item:Thm energy on boundary condition 1} for all $y \in \mathbb{R}^d$, $h_{f,y}(x) = f(\|x-y\|^2)$ is strictly superharmonic on $P$.
\item\label{item:Thm energy on boundary condition 1a} $\omega_N \not\subseteq A_P$, for all $y \in \mathbb{R}^d \setminus P$, $h_{f,y}(x) = f(\|x-y\|^2)$ is strictly superharmonic on $P$, and for all $y \in P$, $h_{f,y}(x)$ is superharmonic on $P$.
\item\label{item:Thm energy on boundary condition 2} $\#( \omega_N \cap A_P) \geq 2$, $f(0) = \infty$, and for all $y \in \mathbb{R}^d$, $h_{f,y}(x)$ is  harmonic on $P \setminus\{y\}$.
\item\label{item:Thm energy on boundary condition 2a} $\omega_N \subseteq A_P$, $f(0) = \infty$, and for all $y \in P$, $h_{f,y}(x)$ is harmonic on $P\setminus\{y\}$.
\item \label{item:Thm energy on boundary condition 3} $f(0) = \infty$, for all $y \in \mathbb{R}^d \setminus P$, $h_{f,y}(x) = f(\|x-y\|^2)$ is strictly superharmonic on $P$, and for all $y \in P$, $h_{f,y}(x)$ is harmonic on $P\setminus\{y\}$.
\item \label{item:Thm energy on boundary condition 4} $\omega_{N,P} = \emptyset$.
\item \label{item:Thm energy on boundary condition 5} $A_P = \partial_{\infty, P} A_P$.
\end{enumerate}
\end{theorem}

\begin{proof}
The proof is similar to that of \cite[Theorem 4.5.6]{BorHS19}.

Our claim follows trivially if condition \ref{item:Thm energy on boundary condition 4} or \ref{item:Thm energy on boundary condition 5} holds. Assume that $\partial_{\infty, P} A_P \subset A_P$ and $| \omega_{N,P} | = M > 0$. Let $B := P \setminus \overline{D}$, with $D$ being the union of the unbounded connected components 
%(this is to include the interval, which has 2 unbounded components) 
of $P \setminus A_P$. Observe that if $G$ is any connected component of $B$, then $\partial_P G \subseteq \partial_P D$. 

Let $\omega_{N, P} = \{ x_1, ..., x_M\}$ and $\omega_{L} = \omega_{N} \setminus  A_P = \{ y_1, ..., y_L\}$, with $L = N-M$. Fixing an index $1 \leq i \leq M$, we set
\begin{equation}
U_i(x):= \sum_{j=1, j \neq i}^{M} f(\|x - x_j\|^2) + \sum_{k=1}^{L} f(\|x - y_k\|^2).
\end{equation}
Let $H = P \setminus \{ x_1, ..., x_{i-1}, x_{i+1}, ..., x_M\}$, which is nonempty and open in $P$. 
If condition \ref{item:Thm energy on boundary condition 1} or \ref{item:Thm energy on boundary condition 1a} holds, then $U_i$ is strictly superharmonic on $H$, since it is a sum of superharmonic functions, at least one of which is strictly superharmonic. By Lemma \ref{lem:strict subharmonicity means not a constant}, $U_i(x)$ is not constant on any relatively open subset of $H$. If condition \ref{item:Thm energy on boundary condition 2} or \ref{item:Thm energy on boundary condition 2a} holds, which can occur only for $q \geq 2$, then by Theorem \ref{thm:Laplace Sign Super Sub Harmonic Equivalence}, $\Delta_P U_i(x) = 0$ for all $x \in H$, so $U_i$ is harmonic on $H$. Since $\lim\limits_{x \rightarrow x_j} U_i(x) = \infty$ for $i \neq j$, $U_i$ is nonconstant on $H$. Thus, due to Theorem \ref{thm:Harmonic and constant on a subset}, we know that $U_i$ is nonconstant on any relatively open subset of $H$. 
If condition \ref{item:Thm energy on boundary condition 3} holds, then one of conditions \ref{item:Thm energy on boundary condition 1a} or \ref{item:Thm energy on boundary condition 2a} holds.

Thus, for any $V \subseteq P$ nonempty and open in $P$, since $U_{i}$ is nonconstant on $V \cap H$, it is nonconstant on $V$.

Now, assume towards a contradiction that $x_i \not\in \partial_{\infty,P} A_P$. Then $x_i \in B$. Let $G$ be the connected component of $B$ that contains $x_i$. Notice that since $B$ is bounded, $G$ is also bounded. Since $U_i(x)$ is lower semicontinuous, it attains its minimum on $\overline{G}$ at some point $z$. Under any of the conditions \ref{item:Thm energy on boundary condition 1}--\ref{item:Thm energy on boundary condition 3}, $U_i(x)$ is superharmonic on all of $P$. Since $U_i(x)$ is not constant on $G$, Theorem \ref{thm:Superharmonic and Minimum means constant} tells us $z \in \partial_P G$. Thus, $z \in \partial_P G \subseteq \partial_P D = \partial_{\infty, P} A_P \subseteq A_P$. Since $\omega_N$ minimizes the $f$-energy on $A$, the function $U_i$ attains its minimum on $A_P$ at the point $x_i$, so we must have $U_i(z) \geq U_i(x_i)$. Since $x_i \in G$, we must have $U_i(z) \leq U_i(x_i)$, so $U_i(z) = U_i(x_i)$. Therefore, $U_i$ attains its minimum in $G$ at the point $x_i$. By Theorem \ref{thm:Superharmonic and Minimum means constant}, the superharmonic function $U_i$ must therefore be constant on $G$, a contradiction. Thus, $x_i \in \partial_{\infty, P} A_P$. Since the index was arbitrary, we have $\omega_{N, P} \subseteq \partial_{\infty, P} A_P$.
\end{proof}

%\RM{NOTE: This means that when our $h_{f,y}$ is harmonic, but $f(0)$ is finite, we can't say anything. This would be the case for $s = -1$ on an interval $[a,b]$. Also, if our $h_{f,y}$ is just superharmonic, it seems like we might not be able to say anything. Do we want to discuss the limitations}

\subsection{Equilibrium for General Superharmonic Kernels on Polytopes}

We now apply Theorem \ref{thm:General Discrete energy, minimum is on lower dim boundary} to polytopes, first for optimal configurations in Theorem \ref{thm:Discrete superharmonic energy on polytopes contained in skeletons} and then for equilibrium measures in Theorem \ref{thm:Support of minimizer for polytopes contained in skeletons, general superharmonic}.

\begin{theorem}\label{thm:Discrete superharmonic energy on polytopes contained in skeletons}
Let $E \subset \mathbb{R}^d$ be a polytope and for  each $k \in \{0, 1, ..., d\}$, let $F_{k,1}, ..., F_{k,M_k}$ be the $k$-dimensional faces of $E$, and let $F_k = \cup_{j=1}^{M_k} F_{k,j}$. Let $f:[0, \infty) \rightarrow (- \infty, \infty]$ be lower semicontinuous and twice continuously differentiable on $(0, \infty)$, and strictly decreasing. Set $q \in \{1, ..., d\}$ and suppose that for some $q$-dimensional hyperplane $P$, $f$ satisfies condition \ref{item:Thm energy on boundary condition 1} or \ref{item:Thm energy on boundary condition 3} of Theorem \ref{thm:General Discrete energy, minimum is on lower dim boundary}. If $\omega_N$ is an $f$-energy minimizing $N$-point configuration on $E$, then $\omega_N \subseteq F_{q-1}$.   
\end{theorem}

\begin{proof}
Clearly $\omega_N \subset F_{d} = E$. Now, suppose for some $k \in \{ q-1, q, ..., d-1\}$, we know that $\omega_N \subset F_{k+1}= \cup_{j=1}^{M_{k+1}} F_{k+1, j}$, so minimizing $E_f$ on $E$ is the same as minimizing $E_f$ on $F_{k+1}$. Suppose $k \geq q$. Since $h_{f,y}$ is superharmonic on $P$ for all $y \in \mathbb{R}^d$, Corollary \ref{cor:Superharmonicity carries up in dimension} tells us that for all $y \in \mathbb{R}^d$ and $j \in \{ 1, ..., M_{k+1}\}$, $h_{f,y}$ is strictly superharmonic on the $(k+1)$-dimensional hyperplane $H$ containing $F_{k+1,j}$, so condition \ref{item:Thm energy on boundary condition 1} of Theorem \ref{thm:General Discrete energy, minimum is on lower dim boundary} is satisfied with $A = F_{k+1}$, telling us that $\omega_N  \cap H \subseteq \partial_{ \infty, H} (F_{k+1} \cap H)$, and so $\omega_N \cap F_{k+1,j} \subset \partial_{\infty, H} (F_{k+1,j}\cap H)$. This outer boundary is a union of $k$-dimensional faces of $F_{k+1, j}$. This in turn means that $\omega_{N} \subseteq F_k$.

If $k = q-1$, then Proposition \ref{prop:Isometries preserve superharmonicity} tells us that for all $j \in \{ 1, ..., M_{k+1}\}$, $f$ satisfies condition \ref{item:Thm energy on boundary condition 1} or \ref{item:Thm energy on boundary condition 3} of Theorem \ref{thm:General Discrete energy, minimum is on lower dim boundary} for the $(k+1)$-dimensional hyperplane  $H$ containing $F_{k+1,j}$, and $A = F_{k+1}$. Thus, $\omega_N  \cap H \subseteq \partial_{\infty, H} (F_{k+1} \cap H)$ and so $\omega_N \cap F_{k+1,j} \subset \partial_{\infty, H} (F_{k+1,j} \cap H)$. This outer boundary is a union of $k$-dimensional faces of $F_{k+1, j}$. This in turn means that $\omega_{N} \subseteq F_k$.

Our claim now follows inductively.
\end{proof}

%\RM{(If we can improve the conditions under which Theorem \ref{thm:General Discrete energy, minimum is on lower dim boundary} holds, we can improve the conditions here. Some of the conditions relied upon knowing where points were or were not. Perhaps we could make an argument guaranteeing when some of these occur for $N$ large enough.)}

\begin{theorem}\label{thm:Support of minimizer for polytopes contained in skeletons, general superharmonic}
Let $E \subset \mathbb{R}^d$ be a polytope and for  each $k \in \{0, 1, ..., d\}$, let $F_{k,1}, ..., F_{k,M_k}$ be the $k$-dimensional faces of $E$, and let $F_k = \cup_{j=1}^{M_k} F_{k,j}$. Let $f:[0, \infty) \rightarrow (- \infty, \infty]$ be lower semicontinuous, twice continuously differentiable on $(0, \infty)$, and strictly decreasing, such that $K_f(x,y) = f(\|x-y\|^2)$ is conditionally strictly positive definite on $E$, and there exists some $\mu \in \mathcal{P}(E)$ such that $I_f[\mu] < \infty$. Set $q \in \{1, ..., d\}$ and suppose that for some $q$-dimensional hyperplane $P$, $f$ satisfies condition \ref{item:Thm energy on boundary condition 1} or \ref{item:Thm energy on boundary condition 3} of Theorem \ref{thm:General Discrete energy, minimum is on lower dim boundary}. Then $\operatorname{supp}(\mu_{E,f}) \subseteq F_{q-1}$. 
\end{theorem}

%\RM{(Is the assumption of strict conditional positive definiteness necessary? If we don't assume it, then is it possible to have a minimizing measure that has its support elsewhere)}

\begin{proof}
Since $K_f$ is conditionally strictly positive definite on $E$ and there is a probability measure that produces finite energy, the equilibrium measure $\mu_{E,f}$ is unique, by Proposition \ref{prop:uniqueness}. Let $\{ \omega_N \}_{N=2}^{\infty}$ be a sequence of $f$-energy minimizing $N$-point configurations on $E$. By Proposition \ref{prop:convergence of minimizer},
$$\nu[\omega_N] := \frac{1}{N} \sum_{x \in \omega_N} \delta_x \overset{*}{\longrightarrow} \mu_{E,f}, \qquad \text{ as } N \rightarrow \infty.$$
Let $x \in \mathbb{R}^d \setminus F_{q-1}$, and $\varepsilon > 0$ such that $B(x, \varepsilon) \cap F_{q-1} = \emptyset$. Since $\mu_{E,f}$ is a finite measure, we may choose $\varepsilon$ sufficiently small so that $\mu_{E,f}(\partial B(x,\varepsilon)) = 0$. Indeed, if $\mu_{E,f}(\partial B (x,\varepsilon))$ were positive for all $\varepsilon \in (0,a)$, for some $a > 0$, then $B(x,a)$ would have infinite measure, which would be a contradiction. By Theorem \ref{thm:Discrete superharmonic energy on polytopes contained in skeletons}, $\# (\omega_N \cap B(x,\varepsilon)) =0 $ for all $N \geq 2$. Using \cite[Theorem 1.6.5]{BorHS19}, we see that, with weak$^*$ convergence,
$$ 0 = \lim_{N \rightarrow \infty} \nu[\omega_N] \big( B(x,\varepsilon) \big) = \mu_{E,f}(B(x,\varepsilon)).$$ 
Thus $x \not\in \operatorname{supp}(\mu_{E,f})$. Our claim now follows.

\end{proof}

\section{Riesz Energy on Hyperplanes}\label{sec:Riesz}

In this section, we apply the results of Section \ref{sec:General kernels} to the Riesz kernels and prove our main results.

Let
\begin{equation}
f_s(t) = \begin{cases}
\frac{1}{s} t^{-s/2} & s \neq 0 \\
- \frac{1}{2} \log(t) & s = 0,
\end{cases}
\end{equation}
so that $K_s(x,y) = f_s(\|x-y\|^2)$. 
%Since the kernels in Section \ref{sec:General kernels} are written in terms of $\|x-y\|^2$, we apply the results there with $f(t) = f_s(\sqrt{t})$.

For a Borel probability measure $\mu \in \mathcal{P}(A)$, we define the potential of $\mu$ to be
\begin{equation}\label{eq:Potential Function def}
U_s^{\mu}(x):= \int_{A} f_s(\|x-y\|^2) d\mu(y).
\end{equation}

Our first goal is to describe the behavior of optimal configurations for the Riesz energy on hyperplanes, which we do in Corollary \ref{cor:Discrete energy, minimum is on lower dim boundary} and Theorem \ref{thm:Discrete energy, minimum for s=-1}. For this, we use the following proposition.

\begin{proposition}\label{prop:Superharmonicity of Riesz on subspace}
Let $P \subseteq \mathbb{R}^d$ be a $q$-dimensional hyperplane. For fixed $y \in \mathbb{R}^d$, let $h_{s,y}(x) = f_s( \| x - y\|^2)$. Then
\begin{itemize}
\item For $s \leq q-2$ and $y \in \mathbb{R}^d$, $h_{s,y}$ is superharmonic on $P$.
\item For $s = q-2$ and $y \in P$, $h_{s,y}$ is harmonic on $P \setminus \{y\}$.
\item For $s <q-2$ and $y \in \mathbb{R}^d$ or $s = q-2$ and $y \in \mathbb{R}^d \setminus P$, $h_{s,y}$ is strictly superharmonic on $P$.
\end{itemize}
\end{proposition}

\begin{proof}
Let $y \in \mathbb{R}^d$ and $x \in P \setminus\{y\}$. Computing the Laplacian, we have that if $s \neq 0$
\begin{align*}
\Delta_P f_{s}( \|x - y\|^2) & = \sum_{j=1}^{q} \frac{\partial^2}{\partial x_j^2} \frac{1}{s} \left( \sum_{k=1}^{d} (x_k - y_k)^2 \right)^{-\frac{s}{2}}\\
& = -  \sum_{j=1}^{q} \frac{\partial}{\partial x_j} \left( \sum_{k=1}^{d} (x_k - y_k)^2 \right)^{-\frac{s}{2}-1} (x_j - y_j) \\
& =  \sum_{j=1}^{q} \left( (s+2) \left( \sum_{k=1}^{d} (x_k - y_k)^2 \right)^{-\frac{s}{2}-2} (x_j - y_j)^2 - \left( \sum_{k=1}^{d} (x_k - y_k)^2 \right)^{-\frac{s}{2}-1} \right)\\
& = \|x - y\|^{-s-2} \left( (s+2) \frac{\sum_{j=1}^{q} (x_j - y_j)^2}{\sum_{k=1}^{d} (x_k - y_k)^2} - q \right) \\
& = \|x - y\|^{-s-2} \left( (s -(q-2)) - (s+2)\sum_{k=q+1}^{d} \frac{y_k^2}{\|x-y\|^2} \right),
\end{align*}
and if $s = 0$
\begin{align*}
\Delta_P f_{0}( \|x - y\|^2) & = - \frac{1}{2} \sum_{j=1}^{q} \frac{\partial^2}{\partial x_j^2} \log \left( \sum_{k=1}^{d} (x_k - y_k)^2 \right)\\
& = -  \sum_{j=1}^{q} \frac{\partial}{\partial x_j} \left( \sum_{k=1}^{d} (x_k - y_k)^2 \right)^{-1} (x_j - y_j) \\
& =  \sum_{j=1}^{q} \left( 2 \left( \sum_{k=1}^{d} (x_k - y_k)^2 \right)^{-2} (x_j - y_j)^2 - \left( \sum_{k=1}^{d} (x_k - y_k)^2 \right)^{-1} \right)\\
& = \|x - y\|^{-2} \left(  2 \frac{\sum_{j=1}^{q} (x_j - y_j)^2}{\sum_{k=1}^{d} (x_k - y_k)^2} - q \right) \\
& = \|x - y\|^{-2} \left( (2-q) - 2\sum_{k=q+1}^{d} \frac{y_k^2}{\|x-y\|^2} \right).
\end{align*}
If $s = q-2$ and $y \in P$, then $\Delta_P h_{s,y}(x) = 0$ for $x \in P \setminus \{y\}$, so $h_{s,y}$ is harmonic on $P \setminus \{y\}$, by Theorem \ref{thm:Laplace Sign Super Sub Harmonic Equivalence}.
If instead $s = q-2$ and $y \in \mathbb{R}^d \setminus P$ or $s < q-2$, then $\Delta_P h_{s,y}(x) < 0$ for $x \in P \setminus \{y\}$, so by Theorem \ref{thm:Laplace Sign Super Sub Harmonic Equivalence}, $h_{s,y}$ is strictly superharmonic on $P\setminus\{y\}$.

If $y \in P$, then $h_{s,y}(y) = \infty$ for $s \geq 0$, and, since $f_s$ is strictly decreasing, $h_{s,y}$ achieves its strict global maximum on $P$ at $y$ for $s < 0$. Hence $h_{s,y}$ satisfies \eqref{eq:Superharmonic Def} at $x = y$ with a strict inequality. Thus, the function is strictly superharmonic at $y$.
\end{proof}

\begin{corollary}\label{cor:Discrete energy, minimum is on lower dim boundary}
Let $P$ be a $q$-dimensional hyperplane in $\mathbb{R}^d$, with $1 \leq q \leq d$, and $A \subset \mathbb{R}^d$ be compact. Let $A_P = A \cap P$. Set $ s \leq q-2$ if $q \geq 2$ and $ s < -1$ if $q = 1$. Suppose that $\omega_N$ is an $s$-energy minimizing $N$-point configuration for $A$. Then $\omega_{N,P} = \omega_N \cap P \subseteq \partial_{\infty, P} A_P$.
\end{corollary}

\begin{proof}
If $q \geq 2$ and $s= q-2$, by Proposition \ref{prop:Superharmonicity of Riesz on subspace}, $f_s(0) = \infty$, $h_{s,y}$ is harmonic on $P \setminus \{y\}$ if $y \in P$ and strictly superharmonic on $P$ if $y \not\in P$.

If $q \in \mathbb{N}$ and $s < q-2$, by Proposition \ref{prop:Superharmonicity of Riesz on subspace}, $h_{s,y}$ is strictly superharmonic on $P$ for all $y \in \mathbb{R}^d$.

Our claim now follows from Theorem \ref{thm:General Discrete energy, minimum is on lower dim boundary}.
\end{proof}

The next theorem treats the case $q = 1$, $s = -1$, which is not covered by Corollary \ref{cor:Discrete energy, minimum is on lower dim boundary}.

\begin{theorem}\label{thm:Discrete energy, minimum for s=-1}
Let $P$ be a $1$-dimensional hyperplane in $\mathbb{R}^d$, and $A \subset \mathbb{R}^d$ be compact. Let $A_P = A \cap P$. Suppose that $s = -1$ and $\omega_N$ is an $s$-energy minimizing $N$-point configuration for $A$, and let $\omega_{N,P} = \omega_N \cap P$. If $\omega_N \subseteq P$, then there is some $z \in\omega_N$ such that $\omega_N \setminus\{z\} \subseteq \partial_{\infty, P} A_P$. Otherwise, $\omega_{N,P} \subseteq \partial_{\infty, P} A_P$.
\end{theorem}

\begin{proof}
If $\omega_N \not\subseteq P$, then by Proposition \ref{prop:Superharmonicity of Riesz on subspace}, condition \ref{item:Thm energy on boundary condition 1a} of Theorem \ref{thm:General Discrete energy, minimum is on lower dim boundary} is satisfied, so our claim follows. If $\omega_N \subseteq P$, then our claim follows from \cite[Theorem 4.5.7]{BorHS19}.
\end{proof}

\subsection{Riesz Energy on Polytopes}

In the following theorem, we apply the results above to optimal configurations for the Riesz energy on polytopes.

\begin{theorem}\label{thm:Discrete Riesz energy on polytopes contained in skeletons}
Let $d \geq 2$, $E \subset \mathbb{R}^d$ be a  polytope and for  each $k \in \{0, 1, ..., d\}$, let $F_{k,1}, ..., F_{k,M_k}$ be the $k$-dimensional faces of $E$, and let $F_k = \cup_{j=1}^{M_k} F_{k,j}$. Suppose $q \in \{1, ..., d\}$, $ s \leq q-2$, and $\omega_N$ is an $s$-energy minimizing $N$-point configuration on $E$. If $s < q-2$ or $q \geq 2$, then $\omega_N \subseteq F_{q-1}$. If $ q = 1$ and $s = -1$, then one of the following occurs:
\begin{enumerate}
\item $\omega_N \subseteq F_0$,
\item for some $j \in \{1, ..., M_1\}$, $\omega_N \subseteq L_{1,j}$, where $L_{1,j}$ is the line containing $F_{1,j}$, and there is some $z \in \omega_N$ such that $\omega_N \setminus \{z\} \subseteq F_0$.
\end{enumerate}    
\end{theorem}

\begin{proof}
For $s < q-2$ or $q \geq 2$, $f_s$ satisfies the conditions of Theorem \ref{thm:Discrete superharmonic energy on polytopes contained in skeletons}, and so the claim follows.

Now let $q = 1$ and $s = -1$. Since $s = -1$ also satisfies the assumptions with $q = 2$, the previous case shows that $\omega_N \subset F_1$, and so minimizing $E_s$ for $E$ is the same as minimizing $E_s$ for $F_1$. Let $j \in \{1, ..., M_1\} $ be such that $\omega_N \not \subset L_{1,j}$, where $L_{1,j}$ is the line containing $F_{1,j}$. By Proposition \ref{prop:Superharmonicity of Riesz on subspace}, $h_{s,z}$ is superharmonic on $L_{1,j}$ for $z \in L_{1,j}$ and strictly superharmonic on $L_{1,j}$ for $z \in \mathbb{R}^d \setminus L_{1,j}$. Thus, condition \ref{item:Thm energy on boundary condition 1a} of Theorem \ref{thm:General Discrete energy, minimum is on lower dim boundary} is satisfied with $A = F_1$, so $\omega_{N}  \cap L_{1,j} \subseteq \partial_{\infty, L_{1,j}} (F_{1} \cap L_{1,j})$ and therefore, $\omega_{N} \cap F_{1,j} \subseteq \partial_{\infty, L_{1,j}} F_{1,j} \subseteq F_0$. Thus, if $\omega_N \not\subseteq L_{1,j}$ for all $j \in \{ 1,..., M_1\}$, $\omega_N \subseteq F_0$.

Suppose instead that $\omega_N \subseteq L_{1,j}$ for some $j \in \{ 1,..., M_1\}$. From Theorem \ref{thm:Discrete energy, minimum for s=-1} with $A = F_1$, we see that there is some $z \in \omega_N$ such that $\omega_N \setminus \{z\} \subseteq \partial_{\infty, L_{1,j}} ( F_1 \cap L_{1,j})$. Thus, if $F_{1,m} \subset L_{1,j}$, then $F_{1,m} \cap \omega_N \setminus \{z\} \subseteq \partial_{\infty, L_{1,j}}  F_{1,m} \subset F_0$.  Suppose that there is some $x \in \omega_N \setminus \{z\}$ such that $x$ is not an extreme point of any $1$-dimensional face contained in $L_{1,j}$. This means that $x$ is not an element of any $1$-dimensional face of $E$ contained in $L_{1,j}$. Since $x \in F_1$, there must be some $i \in \{1, ..., M_1\}$ such that $x \in F_{1,i}$ and $F_{1,i} \not\subset L_{1,j}$. Hence, there is some line $L_{1,i} \neq L_{1, j}$ such that $F_{1,i} \subset L_{1,i}$ and $\{x\} = L_{1,j} \cap L_{1,i}$. Since the points of $\omega_N$ do not all coincide at $x$, $\omega_N \not\subseteq L_{1,i}$, so $x \in F_0$ by the argument above.

\end{proof}

%\RM{(One should expect that for $N > 2$, the points are not all contained on the same line segment, when $s =-1$. Can we prove that, because then this makes the proof easier. However, that might be hard to prove for arbitrary polytopes.)}

We can now prove Theorem \ref{thm:Support of minimizer for polytopes contained in skeletons} and Corollary \ref{cor:log energy minimizer has 1 dimensional support}.

\begin{proof}[Proof of Theorem \ref{thm:Support of minimizer for polytopes contained in skeletons}]
For $-2 < s \leq q-2 $ the Riesz kernel $K_s$ is conditionally strictly positive definite on $E$ \cite[Theorems 4.4.5, 4.4.8]{BorHS19} and there exists $\mu \in \mathcal{P}(E)$ such that $I_s[\mu] < \infty$ \cite[Theorem 4.3.3]{BorHS19}. Thus, if $-2 < s < q-2$ or $-2 < s \leq q-2$ and $q \geq 2$, then the conditions of Theorem \ref{thm:Support of minimizer for polytopes contained in skeletons, general superharmonic} are satisfied, so our claim follows.

Now, suppose that $q=1$ and $s=-1$. Then $\mu_{E,-1}$ is unique, by Proposition \ref{prop:uniqueness}. Let $\{ \omega_N \}_{N=2}^{\infty}$ be a sequence of $(-1)$-energy minimizing $N$-point configurations on $E$. By Proposition \ref{prop:convergence of minimizer},
$$\nu[\omega_N] = \frac{1}{N} \sum_{x \in \omega_N} \delta_x \overset{*}{\longrightarrow} \mu_{E,-1}, \quad \text{ as } N \rightarrow \infty.$$
Let $x \in \mathbb{R}^d \setminus F_{0}$, and $\varepsilon > 0$ such that $B(x, \varepsilon) \cap F_{0} = \emptyset$. Since $\mu_{E,-1}$ is a finite measure, we may choose $\varepsilon$ sufficiently small so that $\mu_{E,-1}(S_{\mathbb{R}^d}(x,\varepsilon)) = 0$. If $d \geq 2$, then Theorem \ref{thm:Discrete Riesz energy on polytopes contained in skeletons} gives $\# (\omega_N \cap B(x,\varepsilon)) \leq 1$ for all $N \geq 2$. If $d = 1$, the same bound follows from Theorem \ref{thm:Discrete energy, minimum for s=-1}. Using \cite[Theorem 1.6.5]{BorHS19}, we see that, with weak$^*$ convergence,
$$ 0 = \lim_{N \rightarrow \infty} \nu[\omega_N] \big( B(x,\varepsilon) \big) = \mu_{E,-1}(B(x,\varepsilon)).$$ 
Thus $x \not\in \operatorname{supp}(\mu_{E,-1})$. Therefore $\operatorname{supp}(\mu_{E,-1}) \subseteq F_0$.

For $s < -1$, $\operatorname{supp}(\mu_{E,s})$ must be a subset of the extreme points of the convex hull of $E$ \cite[Theorem 9]{Bjo56}, which is some subset of the vertices of $E$, and so $\operatorname{supp}(\mu_{E,s}) \subseteq F_0$. 
\end{proof}

\begin{proof}[Proof of Corollary \ref{cor:log energy minimizer has 1 dimensional support}]
Let $F_{1,1}, ..., F_{1,M}$ be the $1$-dimensional faces of $E$, and let $F = \cup_{j=1}^{M} F_{1,j}$. Theorem \ref{thm:Support of minimizer for polytopes contained in skeletons} tells us that $\operatorname{supp}(\mu_{E,0}) \subseteq F$, so $\dim_H(\supp(\mu_{E,0})) \leq 1$. Note that if $\mu_{F,0}$ denotes the equilibrium measure for the logarithmic energy on $F$, then this also means that $\mu_{F,0} = \mu_{E,0}$. Let $V$ be the set of vertices of $E$. Since $V$ is a finite collection of points, it has zero logarithmic capacity, so $\mu_{F,0}(V) = 0$. Since $F \setminus V$ is a finite union of $C^{1,\alpha}$ regular curves, \cite[Theorem 1.3]{DabO26} tells us that $\mu_{F,0}$ must be absolutely continuous with respect to the $1$-dimensional Hausdorff measure $\mathcal{H}_1$ on $F \setminus V$.

Now suppose, indirectly, that $\dim_H(\supp(\mu_{F,0})) < 1$. Then $\mathcal{H}_1(\supp(\mu_{F,0})) = 0$, so $\mu_{F,0}(\supp(\mu_{F,0})) = 0$, a contradiction, since $\mu_{F,0}$ is a probability measure. Our claim now follows.
\end{proof}

\begin{proof}[Proof of Theorem \ref{thm:Minimizers have no isolated points, General}]

Let $\nu \in \mathcal{P}(A)$ be a local minimizer of $I_f$ in the Wasserstein $\infty$-metric, and let $g(r) = f(r) - q$ for $r \in [0, \operatorname{diam}(A)^2]$. Then for all $\lambda \in \mathcal{P}(A)$
$$I_g[\lambda] = I_f[\lambda] - q,$$
so $\nu$ is a local minimizer of $I_g$ in the Wasserstein $\infty$-metric. Note that this also means that $\lim\limits_{r \rightarrow 0^+} \frac{\sqrt{r}}{g(r)} = 0$, and $g(r) < 0$ for $r \in (0, R)$. Since $g$ is continuous and $A$ is compact, $I_g[\nu] < \infty$, and $U_g^{\nu}$ is continuous and therefore bounded on $A$.

Suppose, indirectly, that $\supp(\nu)$ has an isolated point $x \in A$. Then there is some $c \in (0,1]$ and a Borel measure $\mu$ on $A$ such that  $\nu = c \delta_x + \mu$. By Proposition \ref{prop:Frostman for Wasserstein local minimizers} and the fact that $x$ is isolated in $\supp(\nu)$, there is some $r > 0$ such that $\supp(\mu) \subseteq A \setminus B(x,r)$ and for all $y \in B(x,r) \cap A$, $U_g^{\nu} (x) \leq U_g^{\nu}(y)$.

Let $r_1 \in (0, r)$. Since $\supp(\mu) \subseteq A \setminus B(x,r)$ and $g$ is locally Lipschitz on $(0, \operatorname{diam}(A)^2]$, $U_g^{\mu}(y)$ is Lipschitz continuous on $A \cap \overline{B(x,r_1)}$. Indeed, for all $y, y' \in A \cap \overline{B(x,r_1)}$ and $z \in \supp(\mu)$, we have $\|y-z\|^2, \|y'-z\|^2 \in [(r-r_1)^2, \operatorname{diam}(A)^2]$, and $g$ is Lipschitz on this compact interval with some constant $L>0$. Hence
\begin{align*}
|U_g^{\mu}(y) - U_g^{\mu}(y')| & \leq L \int_A \big| \|y-z\|^2 - \|y'-z\|^2 \big| \, d\mu(z)\\
& \leq L \int_A \big| \|y-z\| - \|y'-z\| \big| ( \|y-z\|+ \|y'-z\|)\, d\mu(z)\\
& \leq 2 L \operatorname{diam}(A) (1-c) \|y-y'\|.
\end{align*}
Thus, for some constant $M>0$, for all $y \in A \cap \overline{B(x,r_1)}$, we have
\begin{align*}
U_g^{\nu}(y) & = c g(\|x-y\|^2) + U_g^{\mu}(y) -  U_g^{\mu}(x)+  U_g^{\mu}(x) \\
& \leq c g(\|x-y\|^2) + M \|x-y\|+  U_g^{\mu}(x).
\end{align*}
Since $\lim\limits_{r \rightarrow 0^+} \frac{\sqrt{r}}{g(r)} = 0$ and $g(r) < 0$ for $r \in (0, R)$, there must be some $\rho \in (0, \min\{R,r_1^2\})$ such that for $0<t<\rho$, $c g(t) + M \sqrt{t} < 0$. Since $x$ is not isolated in $A$, there must be some $y \in A$ such that $0 < \|x-y\|^2 < \rho$, and so
$$U_g^{\nu}(y) \leq c g(\|x-y\|^2) + M \|x-y\|+  U_g^{\mu}(x) < U_g^{\mu}(x) + c g(0) = U_g^{\nu}(x),$$
giving us a contradiction.
\end{proof}

\subsection*{Applications to Other Compact Sets: The Cylinder}
We note that the results and methods of this paper give information about equilibrium measures for certain compact sets other than polytopes. One can use Corollary \ref{cor:Discrete energy, minimum is on lower dim boundary} and Theorem \ref{thm:Discrete energy, minimum for s=-1} to determine when mass collects at the boundaries of certain lower dimensional faces of a set, as we did for polytopes in Theorem \ref{thm:Discrete Riesz energy on polytopes contained in skeletons}, and then use Proposition \ref{prop:convergence of minimizer} to determine what set contains the support of the equilibrium measure. 
\begin{example}\label{ex:Cylinder}
    Let $\overline{\mathbb{D}} \subset \mathbb{R}^2$ be the closed unit disc, and consider the cylinder $C = \overline{\mathbb{D}} \times [0,1] \subset \mathbb{R}^3$. We have that
\begin{itemize}
    \item If $1 < s < 3$, $\supp(\mu_{C,s}) = C$ \cite[Theorem 1]{Wal65}.
    \item If $s = 1$, $\supp(\mu_{C,s}) = \partial C$ (see, e.g., \cite[p. 164]{Lan72}, or \cite[Theorem 7.34]{PraT26} with \cite[Theorem 1]{Dah77}, \cite[Theorem 2]{DavJ90}, \cite[Theorem I]{Azz21}, or \cite[Theorem III]{AkmAM19}). 
    \item If $-2 < s < 1$, $\supp(\mu_{C,s}) \subset \partial C$ \cite[Theorem 4.5.8]{BorHS19}.
    \item If $-2 < s \leq 0$, $\supp(\mu_{C,s}) \subset \mathbb{S}^1 \times [0,1]$. Let $a \in [0,1]$, and consider the plane $P$ containing $\overline{\mathbb{D}} \times \{a\}$. Then Corollary \ref{cor:Discrete energy, minimum is on lower dim boundary} tells us that any charge on $\overline{\mathbb{D}} \times \{a\}$ will be on the boundary $\partial_{\infty, P} (C \cap P) = \mathbb{S}^1 \times\{a\}$. 
    \item If $-2 < s \leq -1$, $\supp(\mu_{C,s}) = \mathbb{S}^1 \times \{0,1\}$. Consider the line $L$ containing $\{a\} \times [0,1]$, for some $a \in \mathbb{S}^1$. Then Corollary \ref{cor:Discrete energy, minimum is on lower dim boundary} and Theorem \ref{thm:Discrete energy, minimum for s=-1} tell us that any charge on $\{a\} \times [0,1]$ will be on the boundary $\partial_{\infty, L} (C \cap L) = \{a\} \times\{0,1\}$, with the possible exception of a single particle if $s = -1$ and $\omega_N \subset L$, which becomes negligible as $N \rightarrow \infty$. Thus, $\supp(\mu_{C,s}) \subset \mathbb{S}^1 \times \{0,1\}$, and equality follows from the uniqueness of the equilibrium measure, which implies it must be invariant under isometries of $C$.  For $-2 < s < -1$, one can instead achieve this result from the fact that $\supp(\mu_{C,s})$ is a subset of the extreme points of the convex hull of $C$ \cite[Theorem 9]{Bjo56} and from uniqueness.
    \item If $s = -2$, the minimizers are exactly the probability measures on $\mathbb{S}^1 \times \{0,1\}$ with center of mass $(0,0,\frac{1}{2})$, so the support can be finite or all of $\mathbb{S}^1 \times \{0,1\}$ \cite[Theorems 5 and 6]{Bjo56}.
    \item If $s < -2$, then every minimizing measure is of the form $\frac{1}{2} \big( \delta_{(a, 0)} + \delta_{(-a, 1)} \big)$, with $a \in \mathbb{S}^1$ \cite[Corollary of Theorem 7]{Bjo56}.
\end{itemize}
\end{example}

\section{The Reuleaux triangle}\label{sec:Reuleaux}

For a polytope, Theorem \ref{thm:Support of minimizer for polytopes contained in skeletons} shows that the equilibrium measure is supported on the vertices when $s \leq -1$, while by Corollary \ref{thm:Minimizers have no isolated points} its support has no isolated points when $-1 < s < 0$. Thus, for every polytope, $s = -1$ is the transition value above which the vertices no longer support the equilibrium measure. However, a change in the geometry of the set changes this threshold value. For the Reuleaux triangle, whose boundary consists of three circular arcs, the equilibrium measure is carried by the three vertices only up to an explicit value $s^* \approx -1.05265$, which is strictly less than $-1$.

Let
\begin{equation*}
x_1 = (0,0), \qquad x_2 = \Bigl(-\tfrac{1}{2}, \tfrac{\sqrt{3}}{2}\Bigr), \qquad x_3 = \Big(\tfrac{1}{2}, \tfrac{\sqrt{3}}{2}\Big)
\end{equation*}
be the vertices of an equilateral triangle with side length $1$, and let
\begin{equation*}
T := \bigcap_{j=1}^{3} \overline{B(x_j, 1)} \subset \R^2
\end{equation*}
be the corresponding \emph{Reuleaux triangle}. Its boundary is the union of three circular arcs $C_1$, $C_2$, $C_3$, where $C_j$ is the arc of the unit circle centered at $x_j$ that joins the other two vertices. In particular,
\begin{equation*}
C_1 = \big\{ y(\theta) : \tfrac{\pi}{3} \leq \theta \leq \tfrac{2\pi}{3} \big\}, \qquad y(\theta) := (\cos \theta, \sin \theta),
\end{equation*}
with $y(\pi/3) = x_3$ and $y(2\pi/3) = x_2$. We denote by
\begin{equation*}
\mu_{\mathrm{vert}} := \frac{1}{3} \sum_{j=1}^{3} \delta_{x_j}
\end{equation*}
the uniform probability measure on the vertices of $T$.

\begin{theorem}\label{thm:Reuleaux}
Let $-2 < s < 0$, and let
\begin{equation}\label{eq:Reuleaux threshold}
s^* := \frac{2 \log 2}{\log(2 - \sqrt{3})} \approx -1.05265.
\end{equation}
Then $\mu_{\mathrm{vert}}$ is the $s$-equilibrium measure on $T$ if and only if $s \leq s^*$. In this case, $W_s(T) = \frac{2}{3s}$.
\end{theorem}

Since the equilibrium measure $\mu_{T,s}$ is unique and $T$ is invariant under the rotation by $2\pi/3$ about the centroid of its vertices, an equilibrium measure supported on the vertices must give them equal mass. Theorem \ref{thm:Reuleaux} therefore says that $\supp(\mu_{T,s}) \subseteq \{x_1, x_2, x_3\}$ if and only if $s \leq s^*$. The equilibrium measure for $s^* < s < 0$ is unknown; it must be supported on the boundary, and cannot be concentrated on the vertices. For $s^* < s \leq -1$ the support may or may not be finite, and for $-1 < s < 0$, the support must be uncountably infinite by Corollary \ref{thm:Minimizers have no isolated points}.

The proof of Theorem \ref{thm:Reuleaux} rests on the behavior of the potential of $\mu_{\mathrm{vert}}$ along the arc $C_1$. Since
\begin{align*}
\|y(\theta) - x_1\|^2 & = 1, \\
\|y(\theta) - x_2\|^2 & = 2 + \cos\theta - \sqrt{3} \sin\theta, \\
\|y(\theta) - x_3\|^2 & = 2 - \cos\theta - \sqrt{3} \sin\theta,
\end{align*}
we have, for $\theta \in [\pi/3, 2\pi/3]$,
\begin{equation}\label{eq:Reuleaux potential}
u_s(\theta) := U_s^{\mu_{\mathrm{vert}}}(y(\theta)) = \frac{1}{3s} \Big( 1 + \big(2 + \cos\theta - \sqrt{3} \sin\theta \big)^{-s/2} + \big(2 - \cos\theta - \sqrt{3} \sin\theta \big)^{-s/2} \Big).
\end{equation}
In particular, at the vertex $x_3 = y(\pi/3)$ and at the midpoint $y(\pi/2)$ of $C_1$,
\begin{equation}\label{eq:Reuleaux endpoint values}
\begin{aligned}
u_s(\pi/3) & = \frac{2}{3s}, \\
u_s(\pi/2) & = \frac{1}{3s} \Big( 1 + 2\big(2 - \sqrt{3} \big)^{-s/2} \Big).
\end{aligned}
\end{equation}
The number $s^*$ is the value of $s$ at which these two quantities coincide. Indeed, since $s < 0$ and $\log(2 - \sqrt{3}) < 0$,
\begin{equation}\label{eq:Reuleaux comparison}
\begin{aligned}
u_s(\pi/3) \leq u_s(\pi/2)
& \iff 2 \geq 1 + 2\big(2 - \sqrt{3}\big)^{-s/2} \\
& \iff -\log 2 \geq -\frac{s}{2} \log\big(2 - \sqrt{3}\big) \\
& \iff s \leq s^*,
\end{aligned}
\end{equation}
with equality throughout if and only if $s = s^*$.

\begin{lemma}\label{lem:Reuleaux minimum on arc}
Let $-2 < s < -1$. Then the minimum of $u_s$ on $[\pi/3, \pi/2]$ is attained at $\theta = \pi/3$ or at $\theta = \pi/2$.
\end{lemma}

\begin{proof}
Using the identities
\begin{align*}
2 + \cos\theta - \sqrt{3} \sin\theta & = 4 \cos^2 \frac{\theta + \pi/3}{2}, \\
2 - \cos\theta - \sqrt{3} \sin\theta & = 4 \cos^2 \frac{\theta + 2\pi/3}{2},
\end{align*}
we write \eqref{eq:Reuleaux potential} as
\begin{equation*}
u_s(\theta) = \frac{1}{3s} \bigg[ 1 + \Big( 4 \cos^2 \frac{\theta + \pi/3}{2} \Big)^{-s/2} + \Big( 4 \cos^2 \frac{\theta + 2\pi/3}{2} \Big)^{-s/2} \bigg].
\end{equation*}
Then, for $\theta \in (\pi/3, \pi/2]$,
\begin{align*}
u_s'(\theta)& = \frac{1}{3} \sin \Big( \theta + \frac{\pi}{3} \Big) \Big( 4 \cos^2 \frac{\theta + \pi/3}{2} \Big)^{-s/2-1} + \frac{1}{3} \sin \Big( \theta + \frac{2\pi}{3} \Big) \Big( 4 \cos^2 \frac{\theta + 2\pi/3}{2} \Big)^{-s/2-1} \\
& = \frac{1}{3} \big( a_s(\theta) - b_s(\theta) \big),
\end{align*}
where
\begin{align*}
a_s(\theta) & := \sin \Big( \theta + \frac{\pi}{3} \Big) \Big( 4 \cos^2 \frac{\theta + \pi/3}{2} \Big)^{-s/2-1}, \\
b_s(\theta) & := \sin\Bigl(-\theta - \frac{2\pi}{3} \Bigr) \Big( 4 \cos^2 \frac{\theta + 2\pi/3}{2} \Big)^{-s/2-1}.
\end{align*}
Both $a_s$ and $b_s$ are positive on $(\pi/3, \pi/2]$. As $\theta \rightarrow \pi/3^+$, we have $a_s(\theta) \rightarrow \frac{\sqrt{3}}{2}$, and, writing $\varepsilon = \theta - \pi/3$, 
\begin{equation*}
b_s(\theta) = \sin(\varepsilon) \Big( 2 \sin\frac{\varepsilon}{2} \Big)^{-s-2} \rightarrow 0,
\end{equation*}
because $s < -1$. Hence
\begin{equation*}
\lim_{\theta \rightarrow \pi/3^+} u_s'(\theta) = \frac{\sqrt{3}}{6}.
\end{equation*}

To locate the sign changes of $u_s'$, we consider, for $\theta \in (\pi/3, \pi/2]$,
\begin{align*}
\phi(\theta) := \log \frac{a_s(\theta)}{b_s(\theta)}& = \log\sin \Big( \theta + \frac{\pi}{3} \Big) - \log\sin\Bigl(-\theta - \frac{2\pi}{3} \Bigr) \\
& \quad + \Bigl(-\frac{s}{2} - 1\Bigr) \log\Big( 4 \cos^2 \frac{\theta + \pi/3}{2} \Big) - \Bigl(-\frac{s}{2} - 1\Bigr) \log\Big( 4 \cos^2 \frac{\theta + 2\pi/3}{2} \Big),
\end{align*}
which has the same sign as $u_s'(\theta)$. By the limits above, $\phi(\theta) \rightarrow +\infty$ as $\theta \rightarrow \pi/3^+$, and $\phi(\pi/2) = 0$ because $a_s(\pi/2) = b_s(\pi/2)$. Moreover, 
\begin{align*}
\phi'(\theta)& = \cot \Big(\theta + \frac{\pi}{3} \Big) - \cot \Big(\theta + \frac{2\pi}{3} \Big) + \frac{s+2}{2} \bigg[ \tan \Big(\frac{\theta + \pi/3}{2}\Big) - \tan \Big(\frac{\theta + 2\pi/3}{2}\Big) \bigg] \\
& = \frac{\sqrt{3} - 2(s+2) \sin \big( \frac{\theta + \pi/3}{2}\big) \sin \big( \frac{\theta + 2\pi/3}{2}\big)} {8 \sin \big( \frac{\theta + \pi/3}{2}\big) \sin \big( \frac{\theta + 2\pi/3}{2}\big) \cos \big(\frac{\theta + \pi/3}{2}\big) \cos \big(\frac{\theta + 2\pi/3}{2}\big)} \\
& = \frac{(s+2) \big( \sin\theta + \frac{\sqrt{3}}{2} \big) - \sqrt{3}} {8 \sin \big( \frac{\theta + \pi/3}{2}\big) \sin \big( \frac{\theta + 2\pi/3}{2}\big) \cos \big(\frac{\theta + \pi/3}{2}\big) \bigl( -\cos \big(\frac{\theta + 2\pi/3}{2}\big) \bigr)}.
\end{align*}
Every factor in the last denominator is positive on $(\pi/3, \pi/2]$, so $\phi'(\theta)$ has the same sign as the numerator
\begin{equation*}
n_s(\theta) := (s+2) \Big( \sin\theta + \frac{\sqrt{3}}{2} \Big) - \sqrt{3}.
\end{equation*}
Since $s > -2$, the function $n_s$ is strictly increasing on $[\pi/3, \pi/2]$, and $n_s(\pi/3) = \sqrt{3}(s+1) < 0$. Thus $n_s$ changes sign at most once on $(\pi/3, \pi/2)$, and only from negative to positive. This leaves two cases.

In the first case, $n_s < 0$ on $(\pi/3, \pi/2)$. Then $\phi$ is strictly decreasing on $(\pi/3, \pi/2]$, so $\phi(\theta) > \phi(\pi/2) = 0$ for all $\theta \in (\pi/3, \pi/2)$. Therefore $u_s' > 0$ on $(\pi/3, \pi/2)$, and the minimum of $u_s$ on $[\pi/3, \pi/2]$ is attained at $\theta = \pi/3$.

In the second case, there is $\theta_0 \in (\pi/3, \pi/2)$ such that $\phi$ is strictly decreasing on $(\pi/3, \theta_0]$ and strictly increasing on $[\theta_0, \pi/2]$. Then $\phi(\theta) < \phi(\pi/2) = 0$ for $\theta \in [\theta_0, \pi/2)$. Since $\phi(\theta) \rightarrow +\infty$ as $\theta \rightarrow \pi/3^+$, the function $\phi$ changes sign exactly once on $(\pi/3, \pi/2)$, from positive to negative. Consequently, $u_s'$ changes sign exactly once on $(\pi/3, \pi/2)$, from positive to negative, and the minimum of $u_s$ on $[\pi/3, \pi/2]$ is attained at $\theta = \pi/3$ or at $\theta = \pi/2$.
\end{proof}

\begin{proof}[Proof of Theorem \ref{thm:Reuleaux}]
Let $U := U_s^{\mu_{\mathrm{vert}}}$. Since each vertex is at distance $1$ from the other two, we have $U(x_j) = \frac{2}{3s}$ for $j = 1, 2, 3$. As $-2 < s < 0$, the first Frostman condition in \eqref{eq:Frostman} holds at every point of $T$. Together with the second condition, this forces the constant in \eqref{eq:Frostman} to be $C = U(x_j) = \frac{2}{3s}$. Hence $\mu_{\mathrm{vert}}$ is the $s$-equilibrium measure on $T$ if and only if
\begin{equation}\label{eq:Reuleaux Frostman}
U(x) \geq \frac{2}{3s} \qquad \text{for all } x \in T,
\end{equation}
and in this case $W_s(T) = \frac{2}{3s}$.

Suppose first that $s^* < s < 0$. By \eqref{eq:Reuleaux comparison}, the midpoint $y(\pi/2) \in T$ of the arc $C_1$ satisfies
\begin{equation*}
U(y(\pi/2)) = u_s(\pi/2) < u_s(\pi/3) = \frac{2}{3s}.
\end{equation*}
Thus \eqref{eq:Reuleaux Frostman} fails, and $\mu_{\mathrm{vert}}$ is not the equilibrium measure.

Suppose now that $-2 < s \leq s^*$. It suffices to verify \eqref{eq:Reuleaux Frostman} on the boundary of $T$. To see this, note that $U$ is continuous and, since $s \leq 0$, superharmonic on $\R^2$ \cite[Theorem 4.5.10]{BorHS19}. By the minimum principle in Theorem \ref{thm:Superharmonic and Minimum means constant}, if $U$ attained its minimum over $T$ at an interior point, it would be constant on the interior $T^{\circ}$, which is connected because $T$ is convex, and therefore constant on all of $T$ by continuity. Therefore, the minimum of $U$ over $T$ is attained on $\partial T = C_1 \cup C_2 \cup C_3$.

Next, both $T$ and $\mu_{\mathrm{vert}}$ are invariant under the rotation by $2\pi/3$ about the centroid of the vertices and under the reflection across the vertical axis, so $U$ is invariant under these maps as well. Every point of $\partial T$ is the image under a composition of these maps of a point $y(\theta)$ with $\theta \in [\pi/3, \pi/2]$. Therefore
\begin{equation*}
\min_{x \in T} U(x) = \min_{\theta \in [\pi/3, \pi/2]} u_s(\theta).
\end{equation*}
Finally, since $s \leq s^* < -1$, Lemma \ref{lem:Reuleaux minimum on arc} shows that the minimum on the right-hand side is attained at $\theta = \pi/3$ or at $\theta = \pi/2$, and by \eqref{eq:Reuleaux comparison} we have $u_s(\pi/3) \leq u_s(\pi/2)$. Hence
\begin{equation*}
\min_{x \in T} U(x) = u_s(\pi/3) = \frac{2}{3s},
\end{equation*}
which is \eqref{eq:Reuleaux Frostman}.
\end{proof}

\section{Acknowledgments}
The authors would like to thank Krystal Taylor for the initial inspiration to pursue this project, and Robert Womersley for the helpful numerical experiments that helped direct the investigation for this paper. The authors would also like to thank Dmitriy Bilyk, Almut Burchard, Jos\'e Carrillo, Damian D\k{a}browski, Douglas Hardin, Tuomas Orponen, Edward Saff, Jonathan Schillinger, and Stefan Steinerberger for helpful suggestions and discussions. The second author was funded in part by the NSF Mathematical Sciences Postdoctoral Research Fellowship Grant 2202877.

\medskip
{\bf AI disclosure.} All proofs in this paper were developed by the authors without the use of artificial intelligence tools.

\bibliographystyle{abbrv}
\bibliography{bibliography}

\end{document}